\documentclass[a4paper]{article}

\usepackage{geometry}
\usepackage{amsmath,amssymb,amsthm,mathrsfs}
\usepackage{microtype}
\usepackage{placeins}
\usepackage{authblk}

\usepackage{xcolor}
\definecolor{authorrevision}{RGB}{160,0,160}

\definecolor{linkblue}{RGB}{0,0,128}
\definecolor{citered}{RGB}{128,0,0}
\usepackage[colorlinks=true,linkcolor=linkblue,citecolor=citered,urlcolor=linkblue]{hyperref}
\usepackage{graphicx}

\theoremstyle{plain}
\newtheorem{theorem}{Theorem}[section]
\newtheorem{lemma}[theorem]{Lemma}

\theoremstyle{definition}

\newtheorem{assumption}{Assumption}[section]
\theoremstyle{remark}
\newtheorem{remark}{Remark}[section]
\numberwithin{equation}{section}

\newcommand{\R}{\mathbb R}
\newcommand{\V}{\mathcal V}
\newcommand{\D}{\mathcal D}
\newcommand{\E}{\mathcal E}
\newcommand{\Ew}{\mathscr E}
\newcommand{\I}{\mathcal I}
\newcommand{\Lh}{\mathcal L_h}
\newcommand{\Lb}{\mathcal L_{b,h}}
\newcommand{\Lc}{\mathcal L_b}
\DeclareMathOperator{\Var}{Var}
\DeclareMathOperator{\diam}{diam}

\DeclareMathOperator{\Lips}{Lips}

\DeclareMathOperator{\argmin}{argmin}
\DeclareMathOperator{\dom}{dom}
\DeclareMathOperator{\dist}{dist}

\newcommand{\norm}[1]{\left\lVert#1\right\rVert}
\newcommand{\Norm}[1]{\left|#1\right|}
\newcommand{\CC}[1]{\left\{#1\right\}}
\newcommand{\cc}[1]{\left(#1\right)}

\title{Uniform spectral gaps and long-time error estimates for Voronoi discretizations of the Fokker-Planck equation}
\author[a]{Lei Li\thanks{E-mail: \href{mailto:leili2010@sjtu.edu.cn}{leili2010@sjtu.edu.cn}}}
\author[b]{Jian-Guo Liu\thanks{E-mail: \href{mailto:jliu@math.duke.edu}{jliu@math.duke.edu}}}
\author[c]{Zhen Wang\thanks{E-mail: \href{mailto:wang-zhen@sjtu.edu.cn}{wang-zhen@sjtu.edu.cn}}}
\affil[a]{School of Mathematical Sciences, Institute of Natural Sciences, MOE-LSC, Shanghai Jiao Tong University, Shanghai, 200240, P.R. China.}
\affil[b]{Department of Mathematics, Department of Physics, Duke University, Durham, NC 27708, USA.}
\affil[c]{School of Mathematical Sciences, Shanghai Jiao Tong University, Shanghai, 200240, P.R. China.}
\date{}
\hypersetup{
  pdftitle={Uniform spectral gaps and error estimates over long times for Voronoi discretizations of the Fokker\textendash Planck equation},
  pdfauthor={Lei Li, Jian-Guo Liu, Zhen Wang}
}

\begin{document}
\maketitle

\begin{abstract}
We study Stolarsky finite volume discretizations of the reflecting Fokker-Planck equation on Voronoi meshes. For admissible families of expanding truncated domains, including the full space, we establish a discrete Poincar\'e inequality and a positive spectral gap with constants independent of both the truncation size and mesh size. Under additionally requiring the potential to be strongly convex in the far field, we derive truncation-uniform weighted consistency estimates with first order accuracy, allowing unbounded potential Hessians and yielding exponentially decaying residuals in a discrete weak norm. Combining these stability and consistency results, we obtain exponentially decaying long-time error relative to the continuous reflecting solution on the same truncation. The error bounds are of first order in both space and time in the discrete Gibbs weighted norm, for suitably initialized fully discrete solutions. Numerical experiments illustrate the theoretical results. 
\end{abstract}

\section{Introduction}
The Fokker–Planck equation describes the evolution of probability densities under diffusion and drift and arises in stochastic dynamics, statistical mechanics, and sampling problems~\cite{risken1989fokker,pavliotis2014stochastic,lelievre2016partial}. We consider the Fokker-Planck equation of the following form,
\begin{equation*}
\partial_t\rho=\nabla\cdot(\nabla\rho+\rho\nabla V),
\end{equation*}
where $V:\R^d\to\R$ is a confining potential. Under suitable assumptions on $V$, the equation admits the Gibbs equilibrium
\begin{equation*}
    \pi(\vec{x})=Z^{-1}_\infty\exp{(-V(\vec{x}))},\qquad Z_\infty=\int_{\R^d}{\exp(-V(\vec{x}))}d\vec{x}.
\end{equation*}
Its convergence towards equilibrium is closely related to the Poincar\'e inequality
\begin{equation*}
    \Var_\pi{(f)}\leq C_P\int_{\R^d}{\Norm{\nabla f(\vec{x})}^2}\pi(\vec{x})d\vec{x},
\end{equation*}
which yields exponential convergence of the relative density in $L^2$ norm~\cite{arnold2001convex}. Classical sufficient conditions include uniform convexity through the Bakry-\'Emery criterion~\cite{bakry1985diffusions,bakrygentilledoux2014}, and more general confinement conditions treated by Lyapunov methods~\cite{bakrycattiauxguillin2008,bakry2008simple}. In numerical simulations, the whole-space problem must be approximated on a bounded computational domain. We consider a reflecting truncation $\Omega_b\subset\R^d$, and
\begin{equation}\label{eq:forwardproblem}
    \partial_t\rho=\nabla\cdot(\nabla\rho+\rho\nabla V)=:\Lc^*\rho\quad\text{in }\Omega,\qquad(\nabla\rho+\rho\nabla V)\cdot\vec{n}=0\quad\text{on }\partial\Omega.
\end{equation}
Its equilibrium is the normalized restriction of the Gibbs measure,
\begin{equation*}
    \pi^b=Z^{-1}_b\pi(\vec{x}),\qquad Z_b=\int_{\Omega}{\pi(\vec{x})}d\vec{x}.
\end{equation*}
The relative density $q=\rho/\pi^b$ then satisfies the backward Kolmogorov equation with homogeneous Neumann boundary conditions, 
\begin{equation}\label{eq:continuous}
    \partial_tq=\pi^{-1}\nabla\cdot(\pi\nabla q)=:\Lc q\quad\text{in }\Omega,\qquad\nabla q\cdot\vec{n}=0,\quad\text{on }\partial\Omega.
\end{equation}
For unit total mass, the equilibrium relative density is $q=1$. In the discrete error analysis we take $\Omega=\Omega_{b,h}$.

An important issue in this approximation is the dependence of numerical estimates on the size of the computational domain. Estimates on a fixed bounded domain may involve its diameter, the oscillation of the potential, or bounds on the Gibbs density and its derivatives. Such estimates do not directly provide uniform control as the truncation domain expands. In particular, obtaining a discrete Poincar\'e inequality with a constant independent of the truncation radius requires additional arguments that account for the mesh geometry, the variation of the Gibbs weights, and the reflecting boundary.

Discrete functional inequalities with respect to the Lebesgue measure have been established for finite volume schemes on admissible meshes in~\cite{bessemoulin2015discrete,glitzky2010discrete}. These inequalities provide important tools for the analysis of finite volume schemes on bounded domains. In particular, discrete weighted Poincar\'e inequalities have been employed in~\cite{cances2020large,chainaisherda2020large} to study the long-time behavior of finite volume schemes, with decay estimates that generally depend on the computational domain. For problems posed on the whole space, Li and Liu~\cite{li2020large} established a discrete Poincar\'e inequality and uniform-in-time error estimates for one-dimensional B-schemes, with the error analysis relying on additional boundedness assumptions on derivatives of the drift. More recently, J\"ungel and Schuh~\cite{jungel2026long} obtained quantitative exponential decay for finite volume Markov chains on cubic grids by coupling arguments. For general potentials, the verification of the discrete Bakry-\'Emery criterion relies on Taylor expansions of the transition rates, whose uniform control over expanding domains presents an additional difficulty when derivatives of the potential are unbounded.

Finite volume discretizations of the Fokker-Planck equation have also been studied from the viewpoints of consistency and convergence~\cite{mishev1998finite,eymard2025optimal}. In particular, Heida, Kantner, and Stephan~\cite{heida2021consistency} introduced a family of finite volume schemes based on Stolarsky means, which includes the Scharfetter-Gummel (SG) and square root approximation (SQRA) schemes. And subsequently they developed a consistency theory for elliptic problems without restricting the spatial dimension, establishing first order convergence under $H^2$ regularity of the solution in \cite{heida2022consistency}. Both works concern stationary equations on fixed bounded domains, and their consistency estimates do not address uniformity with respect to an expanding truncation radius, particularly when the potential Hessian becomes unbounded in the far field. In this paper, we study Stolarsky finite volume discretizations for the time-dependent Fokker-Planck equation on admissible families of expanding domains in dimensions $d\geq2$.

One of our main results is a uniform discrete spectral gap for reflecting finite volume schemes on multidimensional Voronoi meshes. Following the Lyapunov approach in \cite{bakrycattiauxguillin2008}, we combine a local Poincar\'e inequality on a bounded convex core domain $\Omega_{0,h}$ with a uniform drift estimate in the far field. Since the geometry of the core domain varies with the mesh size $h$, we employ a piecewise affine reconstruction on the dual Delaunay mesh and establish the uniform John property of the auxiliary domains. This allows us to derive a local discrete Poincar\'e inequality with a constant independent of the mesh size. For the far field analysis, we exploit the geometric structure of Voronoi meshes to establish a uniform drift estimate, with the potential $V(\vec{x})$ itself serving as a discrete Lyapunov function. This argument requires neither global convexity of $V$ nor global boundedness of its Hessian. Moreover, a suitable ordering of the potential across the truncation boundary allows us to transfer the drift estimate from the whole space to the reflecting discrete operator.

Combining these two estimates, we extend the local Poincar\'e inequality to expanding truncated domains $\Omega_{b,h}$. Let $\hat{\pi}^b$ denote the discrete counterpart of the Gibbs measure $\pi^b$, and let $\Ew_{b,h}$ be the corresponding weighted discrete Dirichlet energy, defined in \eqref{eq:Dirichlet}. Under suitable assumptions on the potential, the numerical fluxes and the geometry of the truncations, we establish
\begin{equation*}
    \Var_{\hat\pi^b}(u)\leq C_P\Ew_{b,h}(u),
\end{equation*}
where the Poincar\'e constant $C_P$ is independent of both the truncation size and the mesh size. The key advantage of this approach is that it requires only a local Poincar\'e inequality on the bounded core domain, rather than a direct estimate of the Poincar\'e constant on each expanding computational domain. The resulting uniform spectral gap provides the coercivity needed for the subsequent error analysis.

Under additional assumptions on the initial data and strong convexity of the potential $V(\vec{x})$ outside a bounded region, we exploit the semigroup estimates in \cite{ags2012arxiv,gigli2018lecture} to establish an exponentially decaying weighted consistency estimate in a discrete weak norm. The main difficulty is to obtain an estimate that remains uniform as the computational domain expands, particularly when the Hessian $\nabla^2 V(\vec{x})$ is unbounded. To this end, we combine weighted regularity estimates for the continuous Neumann problem with local flux estimates, relying on local comparisons of Gibbs weights where the potential varies moderately and exploiting the decay of the Gibbs density to control contributions from the far field. Combining the weighted consistency estimate with the uniform discrete spectral gap, we establish the following error estimate over long times for the relative density, provided that the numerical initial data have unit discrete Gibbs mean:
\begin{equation*}
    \norm{\hat{q}(n\Delta t)-q^n}_{0,b,h}\leq Ce^{-\tilde{\eta}n\Delta t}\cc{\norm{\hat{q}(0)-q^0}_{0,b,h}+h+\Delta t}.
\end{equation*}
Here $\hat{q}(t)_K:=q(t,\vec{x}_K)$ denotes the nodal samples of the continuous relative density for the reflecting problem \eqref{eq:continuous}. For a consistent initialization of order one, this estimate yields convergence of order one in both space and time, together with exponential decay of the approximation error in the discrete Gibbs weighted $L^2$ norm. In particular, both the error constant and the decay rate remain uniform as the computational domain expands to the whole space.

The remainder of the paper is organized as follows. Section~\ref{sec:reflecting-scheme} introduces the reflecting Voronoi finite volume schemes. Section~\ref{sec:poincare} establishes a uniform discrete spectral gap. Section~\ref{sec:regularity-consistency} derives weighted consistency estimates and error bounds over long times. Section~\ref{sec:numerics} presents numerical experiments.

\section{The finite volume scheme}\label{sec:reflecting-scheme}
Finite volume methods on Voronoi meshes have been studied extensively in the literature \cite{mishev1998finite,eymard2000finite}.
The Stolarsky finite volume schemes introduced by \cite{heida2021consistency} are designed to preserve the discrete Gibbs equilibrium and the detailed balance structure, which are essential for the subsequent long-time analysis.  In this section, we discuss the Stolarsky finite volume discretization of the time-dependent reflecting Fokker-Planck equation on expanding truncated domains based on Voronoi meshes.

The section is organized as follows. We first introduce the Voronoi mesh structure, its Delaunay dual, and the geometric assumptions used throughout the paper. We then construct the discrete fluxes and the associated forward and backward schemes, and establish their equilibrium and dissipation properties. Finally, we introduce a piecewise affine reconstruction on the dual Delaunay mesh and establish norm equivalences between the discrete and continuous $H^1$ seminorms. The reconstruction provides a useful analytical tool for transferring estimates between the discrete and continuous settings, without modifying the underlying finite volume scheme. Throughout, we always assume $h<1$ and $\Delta t<1$.

\subsection{Voronoi meshes and their geometric properties}\label{subsec:meshes}
To obtain estimates that are uniform over an expanding family of computational domains, we first introduce a global admissible mesh $\mathcal{T}_h=(\V_h,\E_h,\mathcal{P}_h)$ of the whole space $\R^d$. This extends naturally the notion of an admissible finite volume mesh on a bounded domain in \cite[Definition 2.1]{droniou2006mixed} to the whole space, where no boundary is present and hence all faces are interior faces:
\begin{itemize}
    \item (Control volumes) $\V_h$ is a family of nonempty, pairwise disjoint, open convex polyhedral subsets of $\R^d$ such that $\R^d=\bigcup_{K\in\V_h}\overline{K}$;
    \item (interior Faces) $\E_h$ is the family of all common faces $K|L$ of neighboring cells $K,L\in\V_h$, where $K|L$ is the relative interior of $\overline K\cap\overline L$ whenever $\overline K\cap\overline L$ has positive $(d-1)$-dimensional measures;
    \item (Center points) $\mathcal{P}_h=\{\vec{x}_K\}_{K\in\V_h}$ is a family of points indexed by the cells, with $\vec{x}_K\in K$ for all $K\in\V_h$.
\end{itemize}
In this work we discuss the Voronoi meshes. Let $\mathcal P_h=\{\vec{x}_K\}_{K\in\V_h}$ be a locally finite set of distinct sites in $\R^d$, and let $\mathcal T_h=(\V_h,\E_h,\mathcal P_h)$ be the associated Voronoi tessellation. We identify $K\in\mathcal V_h$ with its open Voronoi cell
\begin{equation*}
    K=\CC{\vec{x}\in\R^d:|\vec{x}-\vec{x}_K|<|\vec{x}-\vec{x}_L|\text{ for all }L\neq K}.
\end{equation*}
Write $m_K=|K|$ for its $d$-dimensional measure. We let $K|L\in\E_h$ be the common interior face of neighboring cells $K$ and $L$ with positive $(d-1)$-dimensional measure $m_{K|L}$. We then define the neighboring cells of fixed $K\in\V_h$ as
\begin{equation*}
    \V_K:=\CC{L:K|L\in\E_h}.
\end{equation*}
For Voronoi meshes, the line joining two neighboring sites is orthogonal to their common face \cite{aurenhammer2013voronoi}. This orthogonality is the key geometric property underlying the two-point flux approximation on admissible meshes \cite{eymard2000finite,droniou2006mixed}. As a result, for the unit normal vector $\vec{n}_{K|L}$ pointing outward from cell $K$, we can have
\begin{equation*}
    h_{K|L}=|\vec{x}_L-\vec{x}_K|,\qquad\vec{n}_{K|L}=h^{-1}_{K|L}\cc{\vec{x}_L-\vec{x}_K}.
\end{equation*}

We then introduce meshes on truncated domains, using the additional index $b$ to distinguish truncations from the whole space. Each admissible mesh $\mathcal{T}_{b,h}=(\V_{b,h},\E_{b,h},\mathcal{P}_{b,h})$ associated with a truncated domain $\Omega_{b,h}$ is obtained by restricting the global mesh to a subset of control volumes $\V_{b,h}\subset\V_h$. We require $\V_{b,h}$ to be finite and connected with respect to the adjacency relation induced by $\E_h$,
\begin{equation}\label{eq:s2-truncation}
    \Omega_{b,h}:=\operatorname{int}\Bigl(\bigcup_{K\in\mathcal V_{b,h}}\overline K\Bigr),\quad\E_{b,h}:=\CC{K|L\in\mathcal E_h:K,L\in\mathcal V_{b,h}},\quad\mathcal{P}_{b,h}=\CC{\vec{x}_K:K\in\V_{b,h}}.
\end{equation}
We aim to derive uniform discrete spectral gap and consistency estimates when expanding truncated domain $\Omega_{b,h}$ to $\R^d$. Although only interior faces enter the numerical scheme under the homogeneous Neumann boundary condition, it is convenient for the subsequent analysis to introduce the set of exterior faces:
\begin{equation*}
    \E^{\partial}_{b,h}:=\{K|L\in\mathcal E_h:K\in\mathcal V_{b,h},\text{ and }L\notin\V_{b,h}\}.
\end{equation*}

The geometric dual of a Voronoi tessellation is the Delaunay tessellation \cite{aurenhammer2013voronoi}. In the presence of degeneracies, we triangulate the nonsimplicial Delaunay cells consistently without introducing additional vertices. We denote the resulting Delaunay triangulation of $\R^d$ by $\D_h$ and defer the construction of its truncated counterpart $\D_{b,h}$ to Subsection \ref{sec:reconstruction}. Every face in $\E_h$ has its dual segment as a triangulation edge. A triangulation edge can also join sites whose cells share no face of positive measure. For each vertex $\vec{x}_K\in\mathcal{P}_h$, we define the set of simplices containing $\vec{x}_K$ by
\begin{equation*}
    \D_K:=\{D\in\D_h:\vec{x}_K\in\operatorname{Vert}(D)\}.
\end{equation*}
Similarly, for each simplex $D\in\D_h$, let
\begin{equation*}
    \V_D:=\{K\in\V_h:\vec{x}_K\in\operatorname{Vert}(D)\}.
\end{equation*}
Here $\operatorname{Vert}(D)$ denotes the set of vertices of simplex $D$, which by dual property is also a subset of $\mathcal{P}_h$. To study the convergence of discrete schemes, we introduce the following regularity quantities:
\begin{itemize}
    \item (Mesh size)
    \begin{equation*}
        h:=\max\left\{\sup_{K\in\V_h}\{\diam(K)\},\sup_{D\in\D_h}\{\diam(D)\}\right\},
    \end{equation*}
    where $\diam(K)$ (or $\diam(D)$) is the diameter of $K$ (or $D$);
    \item (Mesh regularity)
    \begin{equation*}
        \alpha:=\min\left\{\inf_{K\in\V_h}\left\{\frac{r_K}{h}\right\},\inf_{D\in\D_h}\left\{\frac{r_D}{h}\right\}\right\},
    \end{equation*}
    where $r_K$ (or $r_D$) is the biggest radius of balls contained in $K$ (or $D$);
    \item (Face nondegeneracy)
    \begin{equation*}
        \beta:=\inf_{K\in\V_h}{\inf_{L\in\V_K}\left\{\frac{m_{K|L}h_{K|L}}{2dm_K}\right\}}.
    \end{equation*}
\end{itemize}
The parameter $\alpha$ controls both the shape regularity and the quasi-uniformity of the Voronoi cells and Delaunay simplices, whereas $\beta$ prevents individual faces from degenerating relative to the corresponding cell volumes.

Denote $B(\vec{x},r)$ as the open ball centered at $\vec{x}$ with radius $r$, and denote $\omega_d$ as the volume of unit ball in $\R^d$. Let $m_D=|D|$ for $D\in\D_h$. Every Voronoi face is dual to an edge of some Delaunay simplex $D\in\D_h$, whose edge lengths are bounded below by $2r_D$ and above by $\diam(D)$. Moreover, each Voronoi face lies in the perpendicular bisector of its two neighboring sites. Consequently,
\begin{equation}\label{eq:meshballs}
    \omega_d\alpha^dh^d\le m_K,m_D\le\omega_dh^d,\qquad2\alpha h\le h_{K|L}\le h,\qquad B(\vec{x}_K,\alpha h)\subset K.
\end{equation}
Since every $D\in\D_K$ is contained in the ball $B(\vec{x}_K,h)$, it follows by \eqref{eq:meshballs} that
\begin{equation}\label{eq:meshcount}
    \Norm{\D_K}\leq\alpha^{-d},\qquad\Norm{\V_D}\leq d+1.
\end{equation}
Another important observation is that, for any unit vector $\vec{v}$ and any Voronoi cell $K\in\V_h$, the ray $\vec{x}_K+s\vec{v}$ intersects a face $K|L$ at some distance $s\leq h$. Then $s\vec{v}\cdot\vec{n}_{K|L}=((\vec{x}_K+s\vec{v})-\vec{x}_K)\cdot\vec{n}_{K|L}\geq 2^{-1}h_{K|L}$ which implies that
\begin{equation}\label{eq:angles}
    \vec{v}\cdot\vec{n}_{K|L}\geq\alpha.
\end{equation}

Throughout, we assume that $\alpha\geq\alpha_*>0$ and $\beta\geq\beta_*>0$ uniformly as $h\to0$. Since these regularity conditions are imposed on the global mesh, the resulting geometric estimates hold uniformly over all truncated meshes, with constants independent of both the mesh size and the truncation size. These estimates will be used in the reconstruction, discrete drift analysis and consistency estimates in the subsequent sections.

\subsection{Discrete fluxes and discrete forward equation}
\label{subsec:flux_scheme}
For each function $f$, let $f_K:=f(\vec{x}_K)$. In particular, $\pi_K:=\pi(\vec{x}_K)$ for $K\in\V_{b,h}$, then
\begin{equation}\label{eq:s2-gibbs}
    \hat{\pi}^b_K=Z^{-1}_{b,h}m_K\pi_K,\qquad Z_{b,h}=\sum_{K\in\V_{b,h}}{m_K\pi_K}.
\end{equation}
We then introduce the discretization of $\pi(\vec{x})$ on $\E_{b,h}$,
\begin{equation}\label{eq:s2-stolarsky}
    \pi_{K|L}:=S(\pi_K,\pi_L),\qquad \hat{\pi}^b_{K|L}:=Z^{-1}_{b,h}m_{K|L}h_{K|L}\pi_{K|L},
\end{equation}
where $S(x,y)$ is the Stolarsky mean satisfying symmetry and positive one-homogeneity~\cite{simic2020stolarsky},
\begin{equation*}
    S(x,y)=S(y,x),\qquad S(ax,ay)=aS(x,y).
\end{equation*}
Although $\hat\pi^b$ is a probability measure on $\V_{b,h}$, notice that $\hat{\pi}^b_{K|L}$ may not be a probability measure on $\E_{b,h}$. The discrete Gibbs measure $\hat{\pi}^b$ describes the equilibrium distribution on the Voronoi cells, whereas the face weights $\hat{\pi}^b_{K|L}$ are introduced to characterize the interaction between neighboring cells. In particular, the latter will serve as the weights in the discrete Dirichlet form rather than as a probability measure. The symmetry and positive homogeneity of the Stolarsky mean ensure that these face weights are independent of the orientation of the corresponding edge and are compatible with the detailed balance structure of the discrete scheme. Throughout by discrete stationary distribution $\hat{\pi}^b$ we always denote $\hat{\pi}^b=\{\hat{\pi}^b_K\}_{K\in\V_{b,h}}$.

The numerical flux on interior face $K|L\in\E_{b,h}$ is defined by
\begin{equation*}
    J_{K|L}:=\frac{m_{K|L}\pi_{K|L}}{h_{K|L}}\cc{\frac{\rho_L}{\pi_L}-\frac{\rho_K}{\pi_K}}\approx\int_{K|L}{\pi(\vec{x})\nabla\cc{\frac{\rho(\vec{x})}{\pi(\vec{x})}}}\cdot\vec{n}_{K|L}d\sigma,
\end{equation*}
and the implicit scheme for \eqref{eq:forwardproblem} writes
\begin{equation}\label{eq:rho}
    \frac{\rho^{n+1}_K-\rho^n_K}{\Delta t}=\frac{1}{m_K}\sum_{L\in\V_K\cap\V_{b,h}}J_{K|L}^{n+1}.
\end{equation}
Here $\rho^n_K$ denotes the approximate density in control volume $K$ at time $n\Delta t$. The numerical flux is antisymmetric with respect to the orientation of each interior face, namely $J_{K|L}=-J_{L|K}$. Consequently, summing the finite volume equations over all retained cells yields conservation of the total discrete mass. The reflecting boundary condition is incorporated naturally by including only neighboring cells within the truncated domain, so that no boundary flux contribution appears in the discrete mass balance,
\begin{equation}
    \sum_{K\in\V_{b,h}}{m_K\rho^n_K}=\sum_{K\in\V_{b,h}}{m_K\rho^{n+1}_K}.
\end{equation}

Let $p_K^n=m_K\rho_K^n$ be the approximate cell mass of $K$. The directed transition rate on an internal face is
\begin{equation*}
    T(K,L)=\frac{m_{K|L}}{m_Kh_{K|L}}\frac{\pi_{K|L}}{\pi_K}=\frac{m_{K|L}}{m_Kh_{K|L}}\mathcal{B}(V_L-V_K),
\end{equation*}
where $\mathcal B(s)=S(e^{-s},1)$, and the second expression follows from homogeneity of the Stolarsky mean $S(x,y)$. It can be verified that
\begin{equation*}
    \mathcal{B}(0)=1,\qquad\mathcal{B}'(0)=-1/2.
\end{equation*}
We then obtain the $B$-schemes for \eqref{eq:forwardproblem},
\begin{equation}\label{eq:master}
    \frac{p^{n+1}_K-p^n_K}{\Delta t}=\sum_{L\in\V_K\cap\V_{b,h}}{\cc{T(L,K)p^{n+1}_L-T(K,L)p^{n+1}_K}}=:\Lb^*p^{n+1}_K.
\end{equation}
In particular, the expansion $\mathcal B(s)=1-\frac12s+O(s^2)$ near $s=0$ ensures the correct first-order response of the numerical transition rates to small potential differences, which is relevant to the consistency of the discrete flux.

\subsection{Detailed balance and backward equation}\label{subsec:detailed_balance}
Naturally, the grid function $\{\hat{\pi}^b_K\}_{K\in\V_{b,h}}$ is still a stationary solution satisfying the detailed balance condition, which establishes the connection between the discrete Gibbs measure, the transition rates and the face weights. In particular, it identifies the discrete Dirichlet form associated with the backward generator.
\begin{equation}
    T(K,L)\hat\pi_K^b=T(L,K)\hat\pi_L^b=h^{-2}_{K|L}\hat{\pi}^b_{K|L}.
\end{equation}
The detailed balance condition ensures that the discrete Gibbs measure is invariant under the forward scheme and that the associated backward generator is self-adjoint with respect to $\hat{\pi}$. Thus, the forward equation for the cell masses and the backward equation for the density ratio are two equivalent formulations of the same discrete dynamics. This change of variables allows us to exploit the symmetry of the discrete generator and to derive stability estimates in the natural weighted $L^2$ space.

Let $q^n_K:=m_K\rho^n_K/\hat\pi_K^b=Z_{b,h}\rho^n_K/\pi_K$, and the discrete scheme for backward equation \eqref{eq:continuous} writes
\begin{equation}\label{eq:gennew}
    \frac{q^{n+1}_K-q^n_K}{\Delta t}=\sum_{L\in\mathcal{V}_K\cap\V_{b,h}}{T(K,L)(q^{n+1}_L-q^{n+1}_K)}=:\Lb q^{n+1}_K.
\end{equation}
This implicit scheme satisfies a maximum principle thanks to the non-negative coefficient $T(K,L)$, 
\begin{equation*}
    \inf_{K\in\mathcal{V}_{b,h}}{q^n_K}\leq\inf_{K\in\mathcal{V}_{b,h}}{q^{n+1}_K}\leq\sup_{K\in\mathcal{V}_{b,h}}{q^{n+1}_K}\leq\sup_{K\in\mathcal{V}_{b,h}}{q^n_{K}}.
\end{equation*}
In addition to the maximum principle, the reversibility of the discrete generator yields dissipation estimates in the weighted $L^2$ space and for the associated discrete Dirichlet form. These properties provide the stability framework required for the subsequent long-time error analysis. In particular, the implicit scheme \eqref{eq:gennew} enjoys a dissipation property as follows
\begin{equation}\label{eq:dissipation}
    \sum_{K\in\V_{b,h}}{\hat{\pi}^b_K\cc{q^{n+1}_K}^2}-\sum_{K\in\V_{b,h}}{\hat{\pi}^b_K\cc{q^n_K}^2}\leq-\Delta t\sum_{K|L\in\E_{b,h}}{\hat{\pi}^b_{K|L}h^{-2}_{K|L}\cc{q^{n+1}_L-q^{n+1}_K}^2},
\end{equation}
and
\begin{equation*}
    \sum_{K|L\in\E_{b,h}}{\hat{\pi}^b_{K|L}h^{-2}_{K|L}\cc{q^{n+1}_L-q^{n+1}_K}^2}-\sum_{K|L\in\E_{b,h}}{\hat{\pi}^b_{K|L}h^{-2}_{K|L}\cc{q^n_L-q^n_K}^2}\leq-\Delta t\sum_{K\in\V_{b,h}}{\hat{\pi}^b_K\cc{\Lb q^{n+1}_K}^2}.
\end{equation*}
These dissipation estimates provide the stability bounds needed to control the discrete solution and its discrete generator in the subsequent weak error analysis, where the centered error is used in the energy estimate; after normalization by its discrete energy seminorm, it is an admissible test function in Subection \ref{subsec:error}. Moreover, combining \eqref{eq:dissipation} and the discrete Poincar\'e inequality to be established in Section \ref{sec:poincare} yields
\begin{equation}
    \Var_{\hat{\pi}^b}(q^n)\leq\cc{1+C^{-1}_P\Delta t}^{-n}\Var_{\hat{\pi}}(q^0).
\end{equation}

\subsection{Reconstructions on Delaunay triangulation}\label{sec:reconstruction}
Reconstruction and consistency for finite volume schemes on irregular meshes are well discussed in~\cite{droniou2018gradient}. For nonconforming finite volume approximations, reconstructions on auxiliary meshes, including diamond meshes, are commonly used to define discrete gradients and study consistency. Here our aim is to establish norm equivalences. In this subsection we propose a reconstruction on the dual Delaunay triangulation $\D_h$ and derive a discrete norm equivalence in Theorem~\ref{thm:H1}. And we always assume the truncated domain $\Omega_{b,h}$ is convex in this subsection. 

To construct a piecewise affine reconstruction of a grid function $u$ defined on $\V_{b,h}$, we first enlarge the set of retained vertices using the dual Delaunay triangulation. More precisely, we define
\begin{equation}\label{eq:D}
    \D_{b,h}:=\bigcup_{K\in\V_{b,h}}{\D_K},\qquad\V^+_{b,h}:=\bigcup_{D\in\D_{b,h}}{\V_D},
\end{equation}
and introduce the corresponding reconstruction domain
\begin{equation*}
    \Omega^+_{b,h}:=\operatorname{int}\cc{\bigcup_{D\in\D_{b,h}}{\overline{D}}}.
\end{equation*}
We emphasize that $\Omega^+_{b,h}$ is an auxiliary domain introduced for the piecewise affine reconstruction and does not necessarily contain the original truncated domain $\Omega_{b,h}$. Let $\dist$ denote the Euclidean distance. Then
\begin{equation*}
    \CC{\vec{x}\in\Omega_{b,h}:\dist(\vec{x},\partial\Omega_{b,h})>h}\subset\Omega^+_{b,h}\subset\CC{\vec{x}\in\R^d:\dist(\vec{x},\Omega_{b,h})<h}
\end{equation*}
Since $\D_{b,h}$ is a triangulation on $\Omega^+_{b,h}$, we can reconstruct the extension $\I_{b,h}u$ to be a piecewise linear interpolation function $\I_{b,h}u(\vec{x})\in H^1(\Omega^+_{b,h})$.

We introduce the assignment mapping $P:\V^+_{b,h}\to\V_{b,h}$, and set the extension $(\I_{b,h}u)_K:=u_{P(K)}$,
\begin{equation}
    P(K)=\left\{\begin{aligned}
        &K,\qquad &K\in\V_{b,h},\\
        &L,\qquad &K\notin\V_{b,h}\text{ with }L|K\in\E^\partial_{b,h}\\
        &\argmin_{L:\D_L\cap\D_K\neq\emptyset}{\Norm{\vec{x}_K-\vec{x}_L}},&\V_K\bigcap\V_{b,h}=\emptyset.
    \end{aligned}\right.
\end{equation}
By construction, every simplex in $\D_{b,h}$ contains at least one retained vertex $\vec{x}_K\in\mathcal{P}_{b,h}$. Consequently, each additional vertex in $\V^+_{b,h}\setminus\V_{b,h}$ shares a Delaunay simplex with at least one retained vertex, allowing its nodal value to be assigned locally from the original grid function. For each exterior vertex in the selected finite outer layer, set its value to that of its chosen retained site. The diameter bounds give
\begin{equation}\label{eq:copydistance}
    |\vec{x}_K-\vec{x}_{P(K)}|\leq h.
\end{equation}
For simplicity, we use the same notation $\I_{b,h}u$ for both the extended grid function and its piecewise affine interpolant. In general, local nodal extension is not necessarily unique, and we fix one such choice for each additional vertex. The point is that $P(K)=L$ uniquely by convexity of $\Omega_{b,h}$ when $\V_{b,h}\bigcap\V_K\neq\emptyset$. Notice that the uniqueness does not hold for the third case. The resulting extension assigns values to the exterior vertices without introducing additional degrees of freedom into the finite volume scheme. Since the discrete operator involves only interior faces in $\E_{b,h}$, no additional flux is introduced across $\partial\Omega_{b,h}$, and the discrete homogeneous Neumann boundary condition remains unchanged. The extension is used solely to construct the piecewise affine reconstruction and establish the corresponding norm equivalences. We then obtain the following theorem.

\begin{theorem}[Reconstruction norm equivalences]\label{thm:H1}
Let $\mathcal{T}_h=(\V_h,\E_h,\mathcal{P}_h)$ be the whole mesh of $\R^d$, and let $\mathcal{T}_{b,h}=(\V_{b,h},\E_{b,h},\mathcal{P}_{b,h})$ be the mesh of a truncated domain $\Omega_{b,h}$. If the truncated domain $\Omega_{b,h}$ is convex, then for each grid function $u$ and its piecewise linear interpolation function $\I_{b,h}u$,
\begin{equation}\label{eq:massboth}
    C(d,\alpha)^{-1}\sum_{K\in\mathcal V_{b,h}}m_Ku_K^2\le\int_{\Omega^+_{b,h}}|\mathcal I_{b,h}u|^2\,dx\le C(d,\alpha)\sum_{K\in\mathcal V_{b,h}}m_Ku_K^2,
\end{equation}
and
\begin{equation}\label{eq:gradboth}
    C(d,\alpha,\beta)^{-1}\sum_{K|L\in\E_{b,h}}\frac{m_{K|L}}{h_{K|L}}|u_L-u_K|^2\le\int_{\Omega^+_{b,h}}|\nabla \mathcal I_{b,h}u|^2dx\le C(d,\alpha,\beta)\sum_{K|L\in\E_{b,h}}\frac{m_{K|L}}{h_{K|L}}|u_L-u_K|^2,
\end{equation}
where the constants are uniform in truncation size and mesh size.
\end{theorem}
The proof is left in Appendix~\ref{app:geometry}. The piecewise linear interpolation function $\I_{b,h}u$ belongs to $H^1(\Omega^+_{b,h})$ and satisfies the classical Poincar\'e-Wirtinger inequality \cite{evans2010partial}, through which we can establish a local discrete Poincar\'e inequality for grid function $u$. In addition, these norm equivalences show that the Delaunay reconstruction preserves both the discrete $L^2$ norm and the discrete energy up to constants depending only on the mesh regularity parameters. In particular, the equivalence constants remain independent of the truncation size.

\begin{remark}[Reconstruction on the whole space]
Let $\mathcal{T}_h=(\V_h,\E_h,\mathcal{P}_h)$ be the whole mesh of $\R^d$. For the fixed triangulation $\mathcal D_h$, the
reconstruction $\mathcal I_hu$ is uniquely determined by the nodal values of $u$. Since no truncation boundary is introduced, the same local estimates yield
\begin{equation*}
    C(d,\alpha)^{-1}\sum_{K\in\V_h}m_Ku_K^2\le\int_{\R^d}|\mathcal I_hu|^2\,dx\le C(d,\alpha)\sum_{K\in\V_h}m_Ku_K^2,
\end{equation*}
and
\begin{equation*}
    C(d,\alpha,\beta)^{-1}\sum_{K|L\in\E_h}\frac{m_{K|L}}{h_{K|L}}|u_L-u_K|^2\le\int_{\R^d}|\nabla \mathcal I_hu|^2dx\le C(d,\alpha,\beta)\sum_{K|L\in\E_h}\frac{m_{K|L}}{h_{K|L}}|u_L-u_K|^2,
\end{equation*}
The equivalence constants depend only on $d,\alpha,\beta$ and are independent of $h$. 
\end{remark}

\section{A uniform discrete spectral gap}\label{sec:poincare}
Discrete functional inequalities have been extensively studied over the past decades. \cite{glitzky2010discrete} derived discrete Sobolev–Poincar\'e inequalities on Voronoi meshes by adapting Sobolev's integral representation and exploiting mesh-geometric estimates; \cite{bessemoulin2015discrete} established discrete functional inequalities by exploiting the continuous embedding of $BV(\Omega)$. These results are restricted to bounded domains, and make use of piecewise constant finite volume reconstructions. 

On the other hand, the Lyapunov method requires a local Poincar\'e constant that is uniform with respect to the mesh size $h$. Since the geometry of the core domain $\Omega_{0,h}$ varies with $h$, we employ a piecewise linear reconstruction and exploit the uniform John property of the auxiliary domains $\Omega^+_{0,h}$. This allows us to apply the continuous Poincar\'e inequality \cite{drelichman2008improved} with a uniform constant and
thereby establish a discrete Poincar\'e inequality on $\Omega_{0,h}$ with a constant independent of $h$ in Subsection \ref{subsec:fixed-domain-variance}.

For expanding families of nested truncated domains, \cite{li2025discrete} established discrete Poincar\'e inequalities in the one-dimensional whole space setting using both the Bakry–\'Emery criterion and Lyapunov methods. However, these approaches cannot be directly extended to higher dimensions due to the lack of monotonicity of the potential $V(\vec{x})$. To overcome this difficulty, we employ the potential $V(\vec{x})$ itself as a Lyapunov function. \cite{jungel2026long} employed a coupling method to establish functional inequalities on cubic meshes also by the Bakry–\'Emery argument. However, their analysis relies on a Taylor expansion of $\nabla^2V(\vec{x})$ in the far field, which leads to a dependence on the mesh size $h$ as the truncated domain expands to the whole space. Here by imposing a monotonicity condition on truncated boundary, via a Lyapunov method introduced in \cite{bakry2008simple}, we can extend a local discrete Poincar\'e inequality to a larger truncated domain (including the whole space) in Subsection \ref{subsec:finite-gap}. 

Let $u$ be a grid function on $\V_{b,h}$. For our discrete problem \eqref{eq:master} setting, define the following discrete Dirichlet form
\begin{equation}\label{eq:Dirichlet}
    \Ew_{b,h}(u):=\sum_{K|L\in\E_{b,h}}{\hat{\pi}^b_{K|L}\Norm{\frac{u_L-u_K}{h_{K|L}}}^2}.
\end{equation}
And we introduce the following discrete norms for simplicity
\begin{equation}
    \norm{u}^2_{0,b,h}:=\sum_{K\in\V_{b,h}}{\hat{\pi}^b_Ku^2_K},\qquad\norm{u}^2_{1,b,h}:=\norm{u}^2_{0,b,h}+\Ew_{b,h}(u).
\end{equation}
These quantities are the discrete counterparts of their continuous analogues. In this section, we aim to establish a uniform spectral gap for the expanding families of nested truncated domains.

\begin{theorem}[Uniform discrete Poincar\'e inequality]\label{thm:spectral_uniform}
    Let $\mathcal{T}_h=(\V_h,\E_h,\mathcal{P}_h)$ be the whole mesh of $\R^d$, and let $\mathcal{T}_{b,h}=(\V_{b,h},\E_{b,h},\mathcal{P}_{b,h})$ be the mesh of a truncated domain $\Omega_{b,h}$. Under Assumptions \ref{ass:N} and \ref{ass:far-field-potential}, if the function $\mathcal{B}(s):=S(e^{-s},1)$ is twice differentiable and convex, then there exists a positive constant $h_0$ such that the following inequality holds for all $0<h<h_0$,
    \begin{equation}\label{eq:spectral_uniform}
        \Var_{\hat{\pi}^b}(u)\leq C(V,d,\alpha,\beta)\Ew_{b,h}(u),
    \end{equation}
    where the constants are uniform in truncation size and mesh size.
\end{theorem}

\subsection{Uniform local Poincar\'e inequalities on core domains}
\label{subsec:fixed-domain-variance}
In this subsection, we aim to establish a discrete Poincar\'e inequality on the bounded core domain $\Omega_{0,h}$. Our approach relies on the continuous Poincar\'e inequality on the enlarged domain $\Omega^+_{0,h}$ via piecewise linear reconstruction. To ensure uniformity with respect to the mesh size, we impose the following geometric conditions on the core domain.

\begin{assumption}\label{ass:domain}
    There exists a bounded domain $\Omega_{0,h}$ satisfying the following conditions:
    \begin{equation*}
        \Omega_{0,h}\text{ is convex},\qquad B(\vec{0},R_1)\subset\Omega_{0,h}
        \subset B(\vec{0},R_2),\qquad\Omega_{0,h}\subset\Omega_{b,h},
    \end{equation*}
    where $R_1$ and $R_2$ are positive constants independent of the mesh size $h$.
\end{assumption}

Since the piecewise linear reconstruction $\I_{0,h}u$ belongs to $H^1(\Omega^+_{0,h})$, one may apply the continuous Poincar\'e inequality on
$\Omega^+_{0,h}$, provided that the domain has suitable geometric properties. However, the resulting Poincar\'e constant generally depends on the geometry of $\Omega^+_{0,h}$, which varies with $h$. To obtain a constant independent of the mesh size, we establish the following uniform John property of the auxiliary domains.

\begin{lemma}[Uniform John property]\label{lem:John}
    Let $\mathcal{T}_{0,h}=(\V_{0,h},\E_{0,h},\mathcal{P}_{0,h})$ be the mesh of a truncated domain $\Omega_{0,h}$. Under Assumption~\ref{ass:domain}, there exist positive constants $h_0$ and $c_0$ such that, for all $0<h<h_0$ and every $\vec{x}\in\Omega^+_{0,h}$, there exists a rectifiable curve $\gamma:[0,\ell]\to\Omega^+_{0,h}$, parametrized by arc length, joining $\vec{x}$ to the origin and satisfying
    \begin{equation}
        \dist\cc{\gamma(s),\partial\Omega^+_{0,h}}\geq c_0s,\qquad 0\leq s\leq\ell.
    \end{equation}
    Consequently, the auxiliary domains $\Omega^+_{0,h}$ are John domains with uniformly positive John constants.
\end{lemma}

The proof of Lemma~\ref{lem:John} is given in Appendix~\ref{app:John}. Together with the uniform boundedness of the diameters of $\Omega^+_{0,h}$,
the uniform John property allows us to apply the improved Poincar\'e inequality \cite[Theorem~3.1]{drelichman2008improved} and obtain
\begin{equation*}
    \int_{\Omega^+_{0,h}}{\Norm{\I_{0,h}u(\vec{x})-\frac{1}{|\Omega^+_{0,h}|}\int_{\Omega^+_{0,h}}{\I_{0,h}u(\vec{y})}\,d\vec{y}}^2}\,d\vec{x}\leq C(R_1,R_2)\int_{\Omega^+_{0,h}}\Norm{\nabla\I_{0,h}u}^2\,d\vec{x},
\end{equation*}
where the constant is independent of the mesh size $h$. Combining this inequality with the norm equivalences in Theorem~\ref{thm:H1}, we obtain the following uniform local discrete Poincar\'e inequality:

\begin{theorem}[Discrete Poincar\'e inequality on fixed domain]\label{thm:spectral_local}
     Let $\mathcal{T}_{0,h}=(\V_{0,h},\E_{0,h},\mathcal{P}_{0,h})$ be the mesh of a truncated domain $\Omega_{0,h}$. Under Assumptions \ref{ass:domain}, if $V(\vec{x})$ is a smooth potential, then for each grid function $u$,
    \begin{equation}
        \Var_{\hat{\pi}^0}(u)\leq C(V,d,\alpha,\beta,R_1,R_2)\Ew_{0,h}(u),
    \end{equation}
    where the constant is independent of mesh size $h$.
\end{theorem}

Theorem~\ref{thm:spectral_local} establishes a local spectral gap on the core domain, uniform in the mesh size $h$. The corresponding constant depends on the oscillation of $\pi(\vec{x})$ over the ball $B(\vec{0},R_1)$. Applying the same argument directly to expanding truncated domains would generally produce constants depending on their size and on the oscillation of the potential. We therefore combine the core estimate with a Lyapunov argument to obtain a Poincar\'e inequality that is uniform in the truncation size.

Throughout this work, we assume that $\Omega_{0,h}$ is a core domain contained in every truncated domain $\Omega_{b,h}$. Hence the coefficient $Z_{b,h}$ is uniformly bounded from below by $Z_{0,h}$. In particular, we can choose $\Omega_{0,h}$ sufficiently large so that the Lyapunov drift estimate holds for $\Lb u_K$ whenever $\vec{x}_K$ lies outside $\Omega_0$. Then by a Lyapunov argument, we can extend the discrete Poincar\'e inequality uniformly to the larger domain $\Omega_{b,h}$.

\subsection{Uniform discrete Poincar\'e inequality via Lyapunov method}\label{subsec:finite-gap}
Inspired by \cite{bakrycattiauxguillin2008}, we combine a local Poincar\'e inequality with a drift condition in the far field to establish a uniform discrete spectral gap in this subsection. The main difficulty is that a local Poincaré inequality on a fixed bounded domain alone cannot control fluctuations in the far field, especially when the computational domain becomes arbitrarily large. The Lyapunov condition provides a uniform dissipative mechanism outside a fixed core region, allowing the global variance to be controlled by the discrete Dirichlet energy together with a local contribution. This combination is the key to obtaining a spectral gap that is independent of the truncation size.

We first introduce the definition of a Lyapunov function in our discrete setting. A Lyapunov function $W=\{W_K\}_{K\in\V_{b,h}}$ is expected to satisfy $W_K\geq1$ for all $K\in\V_{b,h}$, and
\begin{equation}\label{eq:lyapunov}
    \Lb W_K\leq-\theta W_K +M\chi_{\Omega_{0,h}}(\vec{x}_K),\qquad\text{for all }K\in\V_{b,h},
\end{equation}
where $\theta$, $M$ are positive constants, and $\chi_{\Omega_{0,h}}$ is the indicator function of bounded domain $\Omega_{0,h}$ equipped with Voronoi mesh $\mathcal{T}_0=(\V_0,\E_0,\mathcal{P}_0)$.

In Subsection \ref{subsec:reflecting-drift}, we will verified that $V(\vec{x})$ is a Lypunov function satisfying \eqref{eq:lyapunov} if we assume that $V(\vec{x})\geq1$. We emphasize that the argument in this subsection holds for general grid function $W_K\geq1$ satisfying \eqref{eq:lyapunov}. By definition
\begin{equation*}
    1\le-\frac1\theta\frac{\Lb W_K}{W_K}+\frac M\theta\chi_{\Omega_{0,h}}(\vec x_K),\qquad K\in\V_{b,h}.
\end{equation*}
Let $\hat{\pi}^0=Z^{-1}_{0,h}m_K\pi_K$ be the normalized discrete Gibbs measure restricted on $\Omega_0$. Then for each grid function $u$ on $\V_{b,h}$, it holds that
\begin{align*}
    \sum_{K\in\V_{b,h}}{\hat{\pi}^b_Ku^2_K}
    &\leq-\frac{1}{\theta}\sum_{K\in\V_{b,h}}{\hat{\pi}^b_K\frac{u^2_K}{W_K}\Lb W_K}+\frac{M}{\theta}\sum_{K\in\V_{b,h}}{\hat{\pi}^b_Ku^2_K\chi_{\Omega_{0,h}}(\vec{x}_K)}\\
    &=\frac{1}{\theta}\sum_{K|L\in\E_{b,h}}{\hat{\pi}^b_{K|L}\cc{\frac{W^{-1}_Lu^2_L-W^{-1}_Ku^2_K}{h_{K|L}}}\cc{\frac{W_L-W_K}{h_{K|L}}}}+\frac{M}{\theta}\frac{Z_{0,h}}{Z_{b,h}}\sum_{K\in\V_{0,h}}{\hat{\pi}^0_Ku^2_K}.
\end{align*}
A key investigation is
\begin{equation*}
    \left(u_L-u_K\right)^2-\left(\frac{u^2_L}{W_L}-\frac{u^2_K}{W_K}\right)\left(W_L-W_K\right)=\left(u_L\frac{W^{1/2}_K}{W^{1/2}_L}-u_K\frac{W^{1/2}_L}{W^{1/2}_K}\right)^2\geq0,
\end{equation*}
which leads to
\begin{equation*}
    \sum_{K\in\V_{b,h}}{\hat{\pi}^b_Ku^2_K}\leq\frac{1}{\theta}\Ew_{b,h}(u)+\frac{M}{\theta}\frac{Z_{0,h}}{Z_{b,h}}\sum_{K\in\V_{0,h}}{\hat{\pi}^0_Ku^2_K}.
\end{equation*}
Since the above inequality still holds we replace the grid function $u_K$ by $u_K-c$ for arbitrary constant $c$, by variational property of variance we can obtain
\begin{equation}
    \Var_{\hat{\pi}^b}(u)\leq\frac{1}{\theta}\Ew_{b,h}(u)+\frac{M}{\theta}\frac{Z_{0,h}}{Z_{b,h}}\Var_{\hat{\pi}^0}(u)\leq\cc{\frac{1}{\theta}+\frac{M}{\theta}C_{P_0}}\Ew_{b,h}(u),
\end{equation}
where $C_{P_0}$ is the discrete Poincar\'e coefficient on the bounded domain $\Omega_{0,h}$. This completes the proof of Theorem~\ref{thm:spectral_uniform}, and we emphasize that the uniform spectral gap depends on the core domain $\Omega_{0,h}$, and is independent of the large truncated domain $\Omega_{b,h}$. The argument does not require a Poincaré constant for the entire truncation; it uses a uniform drift estimate and a local inequality on the core.

Theorem \ref{thm:spectral_uniform} provides the stability estimate needed for the subsequent error analysis. In particular, it allows the discrete dissipation to control the weighted $L^2$ norm of the zero-mean error uniformly with respect to the truncation radius. Combined with the consistency estimates derived in Section \ref{sec:regularity-consistency}, this uniform coercivity enables us to establish long-time error bounds without deterioration as the computational domain expands.

\subsection{Assumptions and potential drift estimate}\label{subsec:reflecting-drift}
Verifying the Lyapunov condition in the whole space setting is straightforward. However, the introduction of a Neumann boundary condition makes the analysis considerably more involved on a truncated domain. It is important to note that the boundary condition is already incorporated into the discrete operator $\Lb u$, which involves only fluxes across interior faces of $\mathcal{T}_{b,h}=(\V_{b,h},\E_{b,h},\mathcal{P}_{b,h})$. For technical reasons, we introduce the following assumption on the truncated boundary:

\begin{assumption}\label{ass:N}
    The truncated domain $\Omega_{b,h}$ satisfies
    \begin{equation*}
        V_L\ge V_K,\qquad\text{for all }K|L\in\E^\partial_{b,h},\quad K\in\V_{b,h},\quad L\notin\V_{b,h}.
    \end{equation*}
\end{assumption}

The boundary of a truncated domain satisfying this assumption can be viewed as an approximation of a level set of the potential $V(\vec{x})$. This geometric interpretation naturally leads to a reflecting Fokker–Planck equation from the viewpoint of overdamped Langevin dynamics, since $\nabla V(\vec{x})$ is normal to the boundary of level set. Therefore Assumption \ref{ass:N} is a reasonable modeling assumption for reflecting problems. Assumption~\ref{ass:N} is satisfied for several standard confining potentials when the truncation is suitably fitted to the Voronoi mesh. For example, one may assume that the potential exhibits the same asymptotic order of growth in all directions. In particular, if for some $\eta>0$, $h_0>0$ uniform in the truncation size and mesh size such that
\begin{equation*}
    |\nabla V(\vec{x})|\to\infty,\qquad\frac{\sup_{|\vec{y}-\vec{x}|\le h_0}\|\nabla^2V(\vec{y})\|_{\mathrm{op}}}{|\nabla V(\vec{x})|}\to0\quad\text{as }\Norm{\vec{x}}\to\infty,
\end{equation*}
where $\norm{\cdot}_{\mathrm{op}}$ denotes the operator norm, and $\vec{n}\cdot\nabla V(\vec x_K)\ge\eta |\nabla V(\vec x_K)|$, with $\vec{n}$ is the outer-normal of the face $K|L$, then Assumption~\ref{ass:N} holds for all sufficiently small $h$, provided that the retained generators adjacent to the truncation boundary lie sufficiently far from the origin.

Independently of the preceding boundary assumption, we now introduce the following assumption on the potential $V(\vec{x})$:

\begin{assumption}\label{ass:far-field-potential}
    Let $V(\vec{x})$ be a smooth potential. There exist positive constants $a_0$ ,$M_0$ and $R_0$ such that
    \begin{equation*}
        \vec{x}\cdot\nabla V(\vec{x})\geq a_0\Norm{\vec{x}}^2,\qquad\text{for all }\Norm{x}>R_0,
    \end{equation*}
    and
    \begin{equation*}
        V(\vec{x})\leq M_0\Norm{\nabla V(\vec{x})}^2,\quad \norm{\nabla^2V(\vec{x})}_{\mathrm{op}}\leq M_0\Norm{\nabla V(\vec{x})},\qquad\text{for all }\Norm{x}>R_0.
    \end{equation*}
\end{assumption}
The first condition is a radial coercivity assumption, which ensures that $V(\vec{x})$ grows at least quadratically at infinity and, consequently, that the Gibbs density $e^{-V(\vec{x})}$ has at least Gaussian decay. The second condition controls the growth of the Hessian in terms of the gradient, providing a structural bound on the spatial variation of $\nabla V(\vec{x})$. We emphasize that the Hessian $\nabla^2V(\vec{x})$ can be unbounded in our subsequent analysis.

Under above assumptions, we can verify the Lyapunov condition \eqref{eq:lyapunov} for potential $V(\vec{x})$ in the full space, and make use of Assumption \ref{ass:N} to maintain the drift condition near the truncated boundary. Hence, we can indeed establish a discrete Poincar\'e inequality and a positive spectral gap with constants independent of both the truncation size and mesh size.

Without loss of generality we can assume the potential $V(\vec{x})\geq1$ for all $\vec{x}\in\R^d$. The underlying idea is to exploit the dissipative structure of the Fokker-Planck operator induced by the confining potential. In the continuous analogues of the Lyapunov condition, \eqref{eq:lyapunov} provide a means of controlling fluctuations outside a fixed bounded region, while a local Poincaré inequality controls the behavior inside this region. We follow the same strategy in the discrete setting, with the additional difficulty of establishing drift estimates that remain uniform with respect to both the mesh size and the truncation radius. The potential itself serves as a natural candidate for a discrete Lyapunov function, as its radial growth provides confinement in the far field. Here we aim to establish the following result.

\begin{lemma}[Uniform discrete Lyapunov drift estimate]\label{lem:drift}
    Let $\mathcal{T}_h=(\V_h,\E_h,\mathcal{P}_h)$ be the whole mesh of $\R^d$, and let $\mathcal{T}_{b,h}=(\V_{b,h},\E_{b,h},\mathcal{P}_{b,h})$ be the mesh of a truncated domain $\Omega_{b,h}$. Under Assumption \ref{ass:N} and \ref{ass:far-field-potential}, if the function $\mathcal{B}(s):=S(e^{-s},1)$ is twice differentiable and convex, then there exist positive constants $h_0$, $\theta$ and truncated domain $\Omega_{0,h}$ such that the following inequality holds for all $0<h<h_0$
    \begin{equation}\label{eq:drift}
        \Lb V_K\leq-\theta(V,d,\alpha,\beta)V_K,\qquad\text{for all }\vec{x}\notin\Omega_{0,h},
    \end{equation}
    where the constants are uniform in truncation size and mesh size. Moreover, the domain $\Omega_{0,h}$ can be chosen to satisfy Assumption \ref{ass:domain}.
\end{lemma}

To prove Lemma \ref{lem:drift}, we first derive some results for the potential $V(\vec{x})$. For fixed mesh size threshold $h_0$ we define
\begin{equation}
    H_K:=\sup_{|\vec{x}-\vec{x}_K|\leq h_0}{\norm{\nabla^2V(\vec{x})}_{\mathrm{op}}}.
\end{equation}
Let $\vec{v}$ be arbitrary vector with $|\vec{v}|\leq h_0$. Then by Assumption \ref{ass:far-field-potential}, the following inequalities hold for all large enough $|\vec{x}|$,
\begin{equation*}
    -2M_0h_0\Norm{\nabla V(\vec{x}+s\vec{v})}^2\leq\frac{d}{ds}\Norm{\nabla V(\vec{x}+s\vec{v})}^2\leq2M_0h_0\Norm{\nabla V(\vec{x}+s\vec{v})}^2,
\end{equation*}
which implies that
\begin{equation}\label{eq:V_K}
    e^{-2M_0h_0s}\Norm{\nabla V(\vec{x})}^2\leq\Norm{\nabla V(\vec{x}+s\vec{v})}^2\leq e^{2M_0h_0s}\Norm{\nabla V(\vec{x})}^2.
\end{equation}
It follows that
\begin{equation}\label{eq:H_K}
    H_K\leq M_0e^{M_0h_0}\Norm{\nabla V(\vec{x}_K)},\qquad\text{for all }\Norm{\vec{x}_K}>R_0+h_0.
\end{equation}

Since by Assumption \ref{ass:N},
\begin{equation*}
    \Lb V_K=\sum_{L\in\mathcal{V}_K\cap\V_{b,h}}{\frac{m_{K|L}}{m_K}\mathcal{B}(V_L-V_K)\frac{V_L-V_K}{h_{K|L}}}\leq\sum_{L\in\mathcal{V}_K}{\frac{m_{K|L}}{m_K}\mathcal{B}(V_L-V_K)\frac{V_L-V_K}{h_{K|L}}}=:\Lh V_K,
\end{equation*}
it suffices to verify the Lyapunov condition for the non-truncated operator $\Lh$ on the whole space $\R^d$. Hence, to some extent, we obtain the discrete spectral gap uniform in truncation size by establishing a discrete Poincar\'e inequality on the whole space. Here we further assume the function $\mathcal{B}(s):=S(e^{-s},1)$ is twice differentiable and convex. Then
\begin{equation*}
    s\mathcal{B}(s)\leq s\cc{1-\min\CC{0,s/2}}.
\end{equation*}
Recall \eqref{eq:angles}, and there exists a $L^-\in\V_K$ such that
\begin{equation*}
    V_{L^-}-V_K\leq-\alpha h_{K|L^-}\Norm{\nabla V(\vec{x}_K)}+\frac{1}{2}h^2_{K|L^-}H_K.
\end{equation*}
Moreover, it can be verified by the divergence theorem on each cell $K$ that
\begin{equation*}
    \sum_{L\in\V_K}{m_{K|L}\vec{n}_{K|L}}=0,\qquad\sum_{L\in\V_K}{m_{K|L}h_{K|L}}=2dm_K.
\end{equation*}
And by the fundamental theorem of calculus,
\begin{equation*}
    \frac{m_{K|L}h_{K|L}}{m_K}\left(\frac{V_L-V_K}{h_{K|L}}\right)^2=\frac{m_{K|L}h_{K|L}}{m_K}\left(\int^1_0{\vec{n}_{K|L}\cdot\nabla V(\vec{x}_K+s\vec{h}_{K|L})}ds\right)^2,
\end{equation*}
and
\begin{equation*}
    \sum_{L\in\mathcal{V}_K}{\frac{m_{K|L}}{m_K}\frac{V_L-V_K}{h_{K|L}}}=\sum_{L\in\mathcal{V}_K}{\frac{m_{K|L}h_{K|L}}{m_K}\int^1_0}{\int^1_0{s_1\nabla^2V(\vec{x}_K+s_1s_2\vec{h}_{K|L})(\vec{n}_{K|L},\vec{n}_{K|L})}ds_2}ds_1.
\end{equation*}
Consequently, the following inequalities hold for all $|\vec{x}_K|>R_0+h_0$,
\begin{align*}
    \Lh V_K
    &\leq dH_K-\frac{m_{K|L^-}h_{K|L^-}}{2m_K}\cc{\alpha\Norm{\nabla V(\vec{x}_K)}-\frac{h_{K|L^-}}{2}H_K}^2\\
    &\leq dM_0e^{M_0h_0}\Norm{\nabla V(\vec{x}_K)}-\beta\cc{\alpha-2^{-1}M_0h_0e^{M_0h_0}}^2\Norm{\nabla V(\vec{x}_K)}^2),
\end{align*}
where the first inequality is due to definition of $H_K$, the second inequality is due to \eqref{eq:H_K}. Radial coercivity implies
\begin{equation*}
    \Norm{\nabla V(\vec{x}_K)}\geq a_0\Norm{\vec x_K}\qquad\text{for all }\Norm{\vec{x}_K}>R_0.
\end{equation*}
and we can use this lower bound to absorb a linear gradient term in the far field. For large enough $|\vec{x}_K|$ we can have
\begin{equation*}
    \Lh V_K\leq-\frac{\beta}{2}\cc{\alpha-M_0h_0}^2\Norm{\nabla V(\vec{x}_K)}^2\leq-\frac{\beta}{2M_0}\cc{\alpha-M_0h_0}^2V_K.
\end{equation*}
Consequently, we can obtain \eqref{eq:drift} by choosing a small enough $h_0$.

The above estimate shows that the discrete dynamics exhibit a uniform dissipative behavior in the far field, with the confining potential serving as a Lyapunov function. Together with a uniform bound on the discrete generator over the bounded core region $\Omega_0$, this yields the global Lyapunov condition \eqref{eq:lyapunov} with constants independent of the truncation size and mesh size.

\section{Uniform exponentially decaying estimates}\label{sec:regularity-consistency}
Consistency and error estimates for finite volume schemes on general meshes have been extensively studied \cite{mishev1998finite}. In particular, \cite{heida2021consistency} analyzed a family of Stolarsky mean discretizations of the stationary Fokker-Planck operator on bounded domains. And \cite{heida2022consistency} established consistency estimates in arbitrary space dimension by using ball averages instead of pointwise evaluations, thereby overcoming the lack of continuous embedding of $H^2$ into $C^0$ in dimensions $d\geq4$. Here, we consider reflecting problems on a sequence of expanding truncated domains, including the full space. Our main objective is to establish consistency estimates that decay exponentially in time, with constants independent of the truncation size, and then establish an error bound that is uniform with respect to the truncation size and exponentially decaying in time.

Let $q(t,\vec x)$ solve \eqref{eq:continuous} and let $q^n$ solve \eqref{eq:gennew} on the same reflecting truncation. For $K\in\V_{b,h}$, define the exact samples by
\begin{equation}\label{eq:q_hat}
    \hat q_K^n:=q(n\Delta t,\vec x_K),
\end{equation}
and define the centred local truncation error
\begin{equation}\label{eq:E}
    E_K^{n+1}:=\frac{\hat q_K^{n+1}-\hat q_K^n}{\Delta t}-\frac1{\Delta t}\sum_{L\in\V_{b,h}}\hat\pi_L^b(\hat q_L^{n+1}-\hat q_L^n)-\Lb\hat q_K^{n+1}
\end{equation}
Since the consistency error is naturally expressed through discrete fluxes, we measure the residual in a negative discrete Sobolev norm. This formulation allows the flux discrepancies to be estimated through discrete integration by parts and avoids requiring pointwise consistency of the discrete operator $\Lb$, which may not hold on general Voronoi meshes \cite{mishev1998finite}. Hence, we introduce the following weak norm
\begin{equation}\label{eq:weak_error}
    \norm{E^{n+1}}_{-1,b,h}:=\sup_{u}{\sum_{K\in\V_{b,h}}{\hat{\pi}^b_Ku_KE^{n+1}_K}},\qquad\text{s.t. }\sum_{K\in\V_{b,h}}{\hat{\pi}^b_Ku_K}=0,\quad\Ew_{b,h}(u)=1.
\end{equation}
In addition to Assumption \ref{ass:far-field-potential}, we further introduce the following assumptions, which are required for uniform regularity of the exact solution of \eqref{eq:continuous}. We emphasize that neither Assumption \ref{ass:far-field-potential} nor \ref{ass:convexity} requires globally bounded derivatives of the potential.

\begin{assumption}\label{ass:convexity}
    There exist positive constants $K_1$, $R_1$, $K_2$ such that potential $V(\vec{x})$ satisfies
    \begin{equation*}
        \nabla^2V(\vec{x})\succeq K_1I_d,\qquad\text{for all }\Norm{\vec{x}}>R_1.
    \end{equation*}
    and
    \begin{equation*}
        \nabla^2V(\vec{x})\succeq-K_2I_d,\qquad\text{for all }\vec{x}\in\R^d.
    \end{equation*}
\end{assumption}

\begin{assumption}\label{ass:initial}
    The initial function $q_0(\vec{x}):=q(0,\vec{x})\in\dom(\Lc^2)$ for the reflecting problem \eqref{eq:continuous} is smooth and nonnegative. Moreover, there exists a positive constants $M_1$ such that
    \begin{equation*}
        \int_{\Omega_{b,h}}{q_0\cc{\vec{x}}}\pi^b(\vec{x})d\vec{x}=1,\qquad\sum^2_{j=0}{\Lips_{\overline{\Omega_{b,h}}}\cc{\Lc^jq_0\cc{\vec{x}}}}<M_1,
    \end{equation*}
    and the constant $M_1$ is independent of truncation size and mesh size.
\end{assumption}

Here $\Lips_{\overline{\Omega_{b,h}}}(u)$ denotes the Lipschitz seminorm, and $\dom(\Lc)$ denotes the domain of the Neumann realization of $\Lc$ in $L^2(\Omega_{b,h},\pi^b)$, and we set $\dom(\Lc^2)=\{v\in\dom(\Lc):\Lc v\in\dom(\Lc)\}$. Thus, $q_0(\vec{x})\in\dom(\Lc^2)$ incorporates the Neumann compatibility conditions for both $q_0(\vec{x})$ and $\Lc q_0(\vec{x})$. The normalization ensures that the perturbation $u_0(\vec{x}):=q_0(\vec{x})-1$ has zero mean with respect to $\pi^b$. This excludes the constant mode, which is preserved by the Neumann semigroup and would otherwise prevent the perturbation from decaying to zero. The Lipschitz bounds on the initial data and their first two generator iterates provide the uniform control needed to estimate the solution and its first two time derivatives. The initial data may depend on the truncation domain, but the constant $M_1$ is assumed to be independent of the truncation size and mesh size. Under the above assumptions, we can establish the following consistency result uniform in truncation size:

\begin{theorem}[Uniform exponentially decaying consistency error estimate]\label{thm:consistency}
    Let $\mathcal{T}_h=(\V_h,\E_h,\mathcal{P}_h)$ be the whole mesh of $\R^d$, and let $\mathcal{T}_{b,h}=(\V_{b,h},\E_{b,h},\mathcal{P}_{b,h})$ be the mesh of a truncated domain $\Omega_{b,h}$. Under Assumption \ref{ass:N}, \ref{ass:far-field-potential}, \ref{ass:convexity} and \ref{ass:initial}, if the truncated domain $\Omega_{b,h}$ is convex, and the function $\mathcal{B}(s):=S(e^{-s},1)$ is twice differentiable and convex, then there exists a positive constant $h_0$ such that the following inequality holds for all $0<h<h_0$,
    \begin{equation}\label{eq:consistency}
        \norm{E^{n+1}}_{-1,b,h}\leq C(q_0,V,d,\alpha,\beta)e^{-\eta n\Delta t}\left(h+\Delta t\right),
    \end{equation}
    where the constants are uniform in truncation size and mesh size.
\end{theorem}

Using the above consistency estimate and the spectral gap result, we will also establish the uniform decaying error estimate.
Recall that the backward variable represents the density ratio with respect to the discrete stationary distribution.
One chooses the initial datum $q^0$ of the backward equation \eqref{eq:gennew} such that
    \begin{equation}\label{eq:initialq}
        \sum_{K\in\V_{b,h}}\hat{\pi}^b_K q^0_K=1.
    \end{equation}
This normalization requires the initial datum $p^0$ of the discrete forward equation \eqref{eq:master} is a probability measure on $\V_{b,h}$. Note that if $q_K^0=C\hat{q}^0_K$ for some normalizing constant $C$, then $|C-1|=O(h)$. We have the following error estimate.
\begin{theorem}[Uniform exponentially decaying estimate for the total error]\label{thm:total_error_estimate}
    Let $\mathcal{T}_h=(\V_h,\E_h,\mathcal{P}_h)$ be the whole mesh of $\R^d$, and let $\mathcal{T}_{b,h}=(\V_{b,h},\E_{b,h},\mathcal{P}_{b,h})$ be the mesh of a truncated domain $\Omega_{b,h}$. Let equation \eqref{eq:initialq} hold. Under Assumptions \ref{ass:N}, \ref{ass:far-field-potential}, \ref{ass:convexity} and \ref{ass:initial}, if the truncated domain $\Omega_{b,h}$ is convex, and the function $\mathcal{B}(s):=S(e^{-s},1)$ is twice differentiable and convex, then there exist positive constants $h_0$ and $\tilde{\eta}$ such that the following inequality holds for all $0<h<h_0$,
    \begin{equation}\label{eq:total_error_estimate}
        \norm{\hat{q}^n-q^n}_{0,b,h}\leq C(q_0,V,d,\alpha,\beta)e^{-\tilde{\eta}n\Delta t}\left(\norm{\hat{q}^0-q^0}_{0,b,h}+h+\Delta t\right),
    \end{equation}
    where the constants are uniform in truncation size and mesh size.
\end{theorem}
The estimate shows that the fully discrete approximation converges to the sampled continuous solution with an error of order $h+\Delta t$, with the prefactor decaying exponentially in time. In particular, the error bound and its decay rate are independent of the truncation size.

The remainder of this section is devoted to the proofs of Theorems \ref{thm:consistency} and \ref{thm:total_error_estimate}. Subsection \ref{subsec:continuous-regularity} establishes the continuous regularity and Gibbs approximation estimates. Subsections \ref{subsec:temporal-cellwise} and \ref{subsec:face-consistency} control the temporal, cellwise, and flux defects, completing the proof of Theorem \ref{thm:consistency}. Subsection \ref{subsec:error} then combines this consistency estimate with the uniform spectral gap to prove Theorem \ref{thm:total_error_estimate}.

\subsection{Continuous regularity and Gibbs-weight approximation}\label{subsec:continuous-regularity}
We begin with two estimates needed for the consistency analysis. The first concerns the regularity and long-time decay of the continuous Neumann solution, while the second controls the approximation of the Gibbs weight by its discrete counterpart. Both estimates are uniform with respect to the truncation size.

The uniform estimates below follow from reflected diffusion semigroup estimates and weighted second order regularity. Integrating the Hessian bounds along line segments, whose intersections with $B(0,R_1)$ have length at most $2R_1$, gives the dissipativity condition required by \cite[Supplementary Material, Appendix~D.1, Theorem~16]{zheng2022constrained}. The resulting contraction distance is uniformly equivalent to the Euclidean distance, yielding Lipschitz decay for the Neumann semigroup applied to $\Lc^j(q_0-1)$, $j=0,1,2$. The pointwise bounds follow from zero mean and uniform Gibbs moment bounds. Finally, the weighted convex domain is an $\mathrm{RCD}(-K_2,\infty)$ space \cite[Theorem~6.18]{ags2012arxiv}, so \cite[Corollary~3.10]{gigli2018lecture}, applied to $q-1$, gives the weighted $H^2$ decay using $\Lc(q-1)=\partial_tq$.

\begin{theorem}[Neumann semigroup estimates]\label{thm:pde}
Under Assumptions~\ref{ass:far-field-potential}, \ref{ass:convexity} and \ref{ass:initial}, let $u:=q-1$, and let the truncated domains $\Omega_{b,h}$ be convex. Then there exist a positive constant $\eta>0$ such that the following inequalities hold for all $t\geq0$ and $j=0,1,2$:
\begin{equation}\label{eq:pde_lip}
    \Norm{\partial_t^ju(t,\vec{x})}
    \leq C(u_0,V)(1+\Norm{\vec{x}})e^{-\eta t},
    \qquad
    \Lips_{\overline{\Omega_{b,h}}}
    \cc{\partial_t^ju(t,\vec{x})}
    \leq C(u_0,V)e^{-\eta t},
\end{equation}
and
\begin{equation}\label{eq:pde_h2}
    \norm{u(t,\vec{x})}_{H^2(\Omega_{b,h},\pi^b)}
    \leq C(u_0,V)e^{-\eta t}.
\end{equation}
where the constant $C(u_0, V)$ depends only on $u_0(\vec{x}):=u(0,\vec{x})$ and $V(\vec{x})$. At $t=0$, the time derivatives are understood as right derivatives in $L^2(\Omega_{b,h},\pi^b)$, with their Lipschitz continuous representatives.
\end{theorem}

We next examine the additional error introduced by approximating the continuous Gibbs measure with discrete cell weights. Under Assumption \ref{ass:far-field-potential}, by \eqref{eq:V_K} and \eqref{eq:H_K}, for fixed unit vector $\vec{e}:=-\Norm{\nabla V(\vec{x})}^{-1}\nabla V(\vec{x})$ and $0<s<h_0$ with sufficient small $h_0$, we have
\begin{equation*}
    \Norm{\nabla V\cc{\vec{x}+s\vec{e}}-\nabla V(\vec{x})}\leq\cc{e^{M_0s}-1}\Norm{\nabla V\cc{\vec{x}}}\leq2^{-1}\Norm{\nabla V\cc{\vec{x}}}.
\end{equation*}
It follows that
\begin{equation*}
    V\cc{\vec{x}}-V\cc{\vec{x}+s\vec{e}}=-s\int^1_0{\vec{e}\cdot\nabla V(\vec{x}+ss'\vec{e})}ds'\geq2^{-1}s\Norm{\nabla V(\vec{x})}.
\end{equation*}
Recall that we assume $V(\vec{x})\geq1$. Then there exist positive constants $M'_0$ and $R'_0$ such that
\begin{equation}\label{eq:nabla_VK}
    \Norm{\nabla V(\vec{x})}\leq M'_0\Norm{V(\vec{x})},\qquad\text{for all }\Norm{\vec{x}}>R'_0.
\end{equation}
We therefore can find a $h_0>0$ such that the following inequality holds for unit vector $\vec{v}$ and $0<s\leq h_0$,
\begin{equation*}
    V(\vec{x}+s\vec{v})-V(\vec{x})\geq-\frac{1}{2}V(\vec{x}+s\vec{v}),\qquad\text{for all }\Norm{\vec{x}}>R'_0,
\end{equation*}
which implies that
\begin{equation}
    \pi(\vec{x})\left(\frac{\pi(\vec{x}+s\vec{v})}{\pi(\vec{x})}\right)^2\leq Z^{-1}_\infty e^{-V(\vec{x}+s\vec{v})/2}.
\end{equation}
On the remaining compact region, smoothness of $V(\vec{x})$ gives the same estimates up to a constant depending only on $V(\vec{x})$. Thus, after inserting such a constant, the bounds hold for all $\vec{x}\in\R^d$. The preceding comparison shows that the local variation of the Gibbs weight can be controlled by a decaying exponential factor, even in the far field. Together with the coercivity of $V(\vec{x})$, this allows polynomially growing test functions to be handled without introducing truncation-dependent constants. In particular,
\begin{align*}
    \pi(\vec{x})\Norm{\frac{\pi(\vec{x}+s\vec{v})}{\pi(\vec{x})}-1}^2
    &=\pi(\vec{x})\Norm{s\int^1_0{\frac{\pi(\vec{x}+s's\vec{v})}{\pi(\vec{x})}\vec{v}\cdot\nabla V\cc{\vec{x}+s's\vec{v}}}ds'}^2\\
    &\leq C(V)s^2\int^1_0{\Norm{\nabla V\cc{\vec{x}+s's\vec{v}}}^2e^{-V\cc{\vec{x}+s's\vec{v}}/2}}ds'.
\end{align*}
Consequently, we obtain the following weighted approximation result, where the constant depends on the moment of potential $V(\vec{x})$ with respect to $\pi(\vec{x})$.

\begin{lemma}[Uniform consistency estimate for weighted cell averages]\label{lem:stationary}
    Let $\mathcal{T}_h=(\V_h,\E_h,\mathcal{P}_h)$ be the whole mesh of $\R^d$, and let $\mathcal{T}_{b,h}=(\V_{b,h},\E_{b,h},\mathcal{P}_{b,h})$ be the mesh of truncated domain $\Omega_{b,h}$. Under Assumption \ref{ass:far-field-potential} and \ref{ass:convexity}, there exists positive constant $h_0$ such that the following inequality holds for all $0<h<h_0$ and any function $f(\vec{x})$ with polynomial growth,
    \begin{equation}\label{eq:stationary}
        \sum_{K\in\mathcal{V}_{b,h}}{\hat{\pi}^b_K\Norm{\frac{1}{m_K}\int_K{f(\vec{x})\left(\frac{\pi(\vec{x})}{\pi_K}-1\right)}d\vec{x}}^2}\leq C(f,V)h^2,
    \end{equation}
    where the constants are uniform in truncation size and mesh size.
\end{lemma}

Lemma~\ref{lem:stationary} provides a first order weighted quadrature estimate for the Gibbs density, uniformly over the truncated domains. This estimate will be used to control the contributions arising from replacing the continuous Gibbs weight by its discrete approximation in the subsequent consistency analysis. 

\subsection{Temporal and cellwise consistency defects}\label{subsec:temporal-cellwise}
We decompose the consistency residual $E^{n+1}$ into four contributions, corresponding to the temporal discretization, the correction of the discrete Gibbs mean, the cellwise approximation of the continuous operator, and the numerical flux across cell interfaces. More precisely, we write
\begin{align*}
    \cc{E_1^{n+1}}_K&:=\frac{\hat q_K^{n+1}-\hat q_K^n}{\Delta t}-\partial_tq\cc{(n+1)\Delta t,\vec x_K},\\
    \cc{E_2^{n+1}}_K&:=-\frac1{\Delta t}\sum_{L\in\V_{b,h}}\hat\pi_L^b(\hat q_L^{n+1}-\hat q_L^n),\\
    \cc{E_3^{n+1}}_K&:=\partial_tq\cc{(n+1)\Delta t,\vec x_K}
    -\frac1{m_K\pi_K}\int_K\pi(\vec x)\partial_tq\cc{(n+1)\Delta t,\vec x}d\vec x,\\
    \cc{E_4^{n+1}}_K&:=\frac1{m_K\pi_K}\int_K\pi(\vec x)\Lc q\cc{(n+1)\Delta t,\vec x}d\vec x-\Lb\hat q_K^{n+1}.
\end{align*}
Thus $E^{n+1}=E_1^{n+1}+E_2^{n+1}+E_3^{n+1}+E_4^{n+1}$ componentwise. In this subsection, we estimate the first three contributions, leaving the flux defect $E_4^{n+1}$ to Subsection~\ref{subsec:face-consistency}.

The temporal defect $E_1^{n+1}$ is controlled by the second time derivative of the continuous solution. Indeed, the integral remainder gives
\begin{equation*}
    \cc{E^{n+1}_1}_K=-\Delta t\int^1_0{\int^1_0{s_1\partial_{tt}q\left((n+1-s_1s_2)\Delta t, \vec{x}_K\right)}ds_2}ds_1.
\end{equation*}
By \eqref{eq:pde_lip}, the second time derivative decays exponentially and grows at most linearly in space. Hence ,the exponential decay of $\hat{\pi}^b$ controls the polynomial spatial growth and yields a first order temporal consistency bound.

For the cellwise defect $E_3^{n+1}$, the approximation error comes from two sources: the spatial variation of $\partial_tq((n+1)\Delta t,\vec{x})$ within each cell and the replacement of the continuous Gibbs density by its value at the mesh site. To make this distinction explicit, we write
\begin{align*}
    \cc{E^{n+1}_3}_K
    &=\frac{1}{m_K}\int_K{\left(\partial_tq\left((n+1)\Delta t,\vec{x}_K\right)-\partial_tq\left((n+1)\Delta t,\vec{x}\right)\right)}d\vec{x}\\
    &\quad-\frac{1}{m_K}\int_K{\cc{\frac{\pi(\vec{x})}{\pi_K}-1}\partial_tq\left((n+1)\Delta t,\vec{x}\right)}d\vec{x}
\end{align*}
The first difference is bounded by the Lipschitz estimate in \eqref{eq:pde_lip}. The second is controlled by the local comparison of Gibbs weights and the corresponding weighted moment estimates. In particular, these estimates allow the spatial growth of the potential-dependent factors to be absorbed by the decay of the Gibbs density, uniformly over the truncated domains.

We summarize the resulting estimates in the following lemma:

\begin{lemma}[Volume error estimate]\label{lem:volume_error}
    Let $\mathcal{T}_h=(\V_h,\E_h,\mathcal{P}_h)$ be the whole mesh of $\R^d$, and let $\mathcal{T}_{b,h}=(\V_{b,h},\E_{b,h},\mathcal{P}_{b,h})$ be the mesh of a convex truncated domain $\Omega_{b,h}$. Under Assumption \ref{ass:far-field-potential}, \ref{ass:convexity} and \ref{ass:initial}, there exists positive constant $h_0$ such that the following inequality holds for all $0<h<h_0$,
    \begin{equation}\label{eq:volume_error}
        \norm{E^{n+1}_1}_{0,b,h}\leq C(q_0,V)e^{-\eta n\Delta t}\Delta t,\qquad\norm{E^{n+1}_3}_{0,b,h}\leq C(q_0,V)e^{-\eta n\Delta t}h
    \end{equation}
    where the constants are uniform in truncation size and mesh size.
\end{lemma}

It remains to consider the mean-correction term $E_2^{n+1}$. By its definition, $E_2^{n+1}$ is constant over all mesh cells. Moreover, the continuous Neumann evolution preserves the Gibbs mean, so that
\begin{equation}\label{eq:E_3}
    E^{n+1}_2=-\sum_{K\in\V_{b,h}}{\hat{\pi}^b_K\int^1_0{\partial_tq\cc{(n+s)\Delta t,\vec x_K}}ds}=-\sum_{K\in\V_{b,h}}{\hat{\pi}^b_K\int^1_0{\cc{E^{n+s}_3}_K}ds}.
\end{equation}
For the weak consistency estimate, however, this additional bound is not needed. Since $E_2^{n+1}$ is a constant grid function and the test functions in \eqref{eq:weak_error} have zero discrete Gibbs mean, its contribution vanishes, that is, $\|E^{n+1}_2\|_{-1,b,h}=0$. Therefore, applying the uniform discrete Poincaré inequality of Theorem~\ref{thm:spectral_uniform} and Lemma~\ref{lem:volume_error}, we obtain
\begin{equation}
    \norm{E^{n+1}_1+E^{n+1}_2+E^{n+1}_3}_{-1,b,h}\leq C(q_0,V,d,\alpha,\beta)e^{-\eta n\Delta t}\cc{h+\Delta t}.
\end{equation}
The constant is independent of the truncation size and mesh size. Thus, the temporal and cellwise contributions satisfy the required truncation-uniform weak consistency estimate. The remaining contribution arises from the numerical flux across cell interfaces and is treated in the next subsection.

\subsection{Flux consistency estimates}\label{subsec:face-consistency}
We now consider the flux consistency defect $E_4^{n+1}$. For each interior face $K|L\in\E_{b,h}$, we decompose the flux discrepancy into the variation of the Gibbs weight and the approximation of the normal derivative. More precisely, define
\begin{equation*}
    \cc{J^{n+1}_1}_{K|L}:=\frac{1}{m_{K|L}}\int_{K|L}{\cc{\frac{\pi(\vec{x})}{\pi_{K|L}}-1}\vec{n}_{K|L}\cdot\nabla q\left((n+1)\Delta t,\vec{x}\right)}d\sigma,
\end{equation*}
and
\begin{equation*}
    \cc{J^{n+1}_2}_{K|L}:=\frac{1}{m_{K|L}}\int_{K|L}{\left(\vec{n}_{K|L}\cdot\nabla q\left((n+1)\Delta t,\vec{x}\right)-\frac{\hat{q}^{n+1}_L-\hat{q}^{n+1}_K}{h_{K|L}}\right)}d\sigma.
\end{equation*}
The first term measures the discrepancy between the continuous and discrete Gibbs weights, whereas the second is the local normal gradient defect. Then for each $K\in\mathcal{V}_{b,h}$, by the divergence theorem,
\begin{equation*}
    \cc{E^{n+1}_4}_K=\sum_{L\in\mathcal{V}_K\cap\V_{b,h}}{\frac{m_{K|L}\pi_{K|L}}{m_K\pi_K}\cc{\cc{J^{n+1}_1}_{K|L}+\cc{J^{n+1}_2}_{K|L}}}.
\end{equation*}
And for each test function $u$ satisfying the constraints in \eqref{eq:weak_error}, discrete integration by parts yields
\begin{equation}
    \sum_{K\in\V_{b,h}}{\hat{\pi}^b_Ku_K\cc{E^{n+1}_4}_K}=-\sum_{K|L\in\E_{b,h}}{\hat{\pi}^b_{K|L}\cc{\frac{u_L-u_K}{h_{K|L}}}\cc{\cc{J^{n+1}_1}_{K|L}+\cc{J^{n+1}_2}_{K|L}}}.
\end{equation}
Consequently, the Cauchy-Schwarz inequality gives
\begin{equation*}
    \norm{E^{n+1}_4}^2_{-1,b,h}\leq2\sum_{K|L\in\E_{b,h}}{\hat{\pi}^b_{K|L}\cc{J^{n+1}_1}^2_{K|L}}+2\sum_{K|L\in\E_{b,h}}{\hat{\pi}^b_{K|L}\cc{J^{n+1}_2}^2_{K|L}}. 
\end{equation*}
Thus, the weak consistency estimate reduces to controlling two weighted facewise defects.

\begin{lemma}[Flux consistency estimates]\label{lem:flux_error}
    Let $\mathcal{T}_h=(\V_h,\E_h,\mathcal{P}_h)$ be the whole mesh of $\R^d$, and let $\mathcal{T}_{b,h}=(\V_{b,h},\E_{b,h},\mathcal{P}_{b,h})$ be the mesh of a convex truncated domain $\Omega_{b,h}$. Under Assumption \ref{ass:far-field-potential}, \ref{ass:convexity} and \ref{ass:initial}, then there exists positive constant $h_0$ such that the following inequality holds for all $0<h<h_0$,
    \begin{equation}\label{eq:flux_error}
        \norm{E^{n+1}_4}_{-1,b,h}\leq C(q_0,V,d)e^{-\eta n\Delta t}h,
    \end{equation}
    where the constants are uniform in truncation size and mesh size.
\end{lemma}

The estimate for $J_1^{n+1}$ follows by combining the local comparability of the Gibbs weights with the Lipschitz bound in \eqref{eq:pde_lip}. Recall $\min\{\pi_K,\pi_L\}\leq\pi_{K|L}\leq\max\{\pi_K,\pi_L\}$, and we have $\pi_{K|L}=\lambda\pi_K+(1-\lambda)\pi_L$ for some $\lambda\in[0,1]$. Hence, by convexity,
\begin{equation}\label{eq:pi_KL}
    \begin{aligned}
        \pi_{K|L}\Norm{\frac{\pi(\vec{x})}{\pi_{K|L}}-1}^2
    &\leq\lambda\pi_K\Norm{\frac{\pi(\vec{x})}{\pi_K}-1}^2+(1-\lambda)\pi_L\Norm{\frac{\pi(\vec{x})}{\pi_L}-1}^2\\
    &\leq\max\CC{\pi_K\Norm{\frac{\pi(\vec{x})}{\pi_K}-1}^2,\pi_L\Norm{\frac{\pi(\vec{x})}{\pi_L}-1}^2}.
    \end{aligned}
\end{equation}
Then by a similar argument in the proof of Lemma~\ref{lem:stationary}, the exponential decay of the Gibbs density controls the potential factors arising from the variation of the weights in the far field. Consequently, we obtain a weighted estimate with a constant independent of the truncation size.

The estimate for the normal gradient defect $J_2^{n+1}$ requires a different argument, since the weighted $H^2$ regularity in Theorem~\ref{thm:pde} does not provide pointwise bounds on the Hessian. We use the local consistency estimate based on ball averages in \cite{heida2022consistency} and estimate the additional error arising from the pointwise discretization.
The truncation-uniform weighted estimate is then obtained by combining the weighted $H^2$ and Lipschitz estimates with the far-field decay of the Gibbs measure. The proof of Lemma~\ref{lem:flux_error} is given in Appendix~\ref{app:weighted}.

Finally, combining Lemma~\ref{lem:flux_error} with the temporal and cellwise estimates from Subsection~\ref{subsec:temporal-cellwise}, we obtain the weak consistency estimate in Theorem~\ref{thm:consistency}, which is uniform with respect to the truncation size.

\subsection{Uniform exponentially decaying error estimate}\label{subsec:error}
With the uniform spectral gap established in Theorem \ref{thm:spectral_uniform} and the uniform consistency estimate in Theorem \ref{thm:consistency}, we prove Theorem \ref{thm:total_error_estimate} for an error bound that is uniform with respect to the truncation size and exponentially decaying in time. The proof proceeds by first estimating the zero-mean component of the error and then controlling its discrete mean.

\begin{proof}[Proof of Theorem \ref{thm:total_error_estimate}]
The discrete forward scheme \eqref{eq:master} preserves the total mass, owing to the antisymmetry of the numerical fluxes and the reflecting boundary condition. Then, the normalization\eqref{eq:initialq} is preserved at every time step. Consequently, the numerical solution $q^n-1$ has zero mean with respect to the discrete Gibbs measure for all $n\geq 0$, allowing the application of the uniform discrete Poincar\'e inequality for the weighted $L^2$ norm of functions with zero discrete mean.

Let $\hat q^n_K$, defined in \eqref{eq:q_hat}, be the samples of the exact solution at the mesh points. We define the total error by
\begin{equation}\label{eq:e}
    e^n_K:=\hat{q}^n_K-q^n_K,
\end{equation}
Since the numerical solution preserves its discrete Gibbs mean, whereas the sampled exact solution does not necessarily do so, the total error may have a nonzero discrete mean. We therefore introduce the discrete mean error
\begin{equation}\label{eq:mean_error}
    \bar{e}^n:=\sum_{K\in\mathcal{V}_{b,h}}{\hat{\pi}^b_K\hat{q}^n_K}-\sum_{K\in\mathcal{V}_{b,h}}{\hat{\pi}^b_Kq^n_K}=\sum_{K\in\mathcal{V}_{b,h}}{\hat{\pi}^b_K\hat{q}^n_K}-1.
\end{equation}
The discrete mean error $\bar e^n$ represents the component of the total error in the direction of constant functions. Consequently, subtracting $\bar e^n$ from $e^n$ yields a mean zero error with respect to the discrete Gibbs measure. We shall first estimate this zero-mean component and then control the discrete mean error separately.

Using the centered residual defined in \eqref{eq:E} and subtracting the numerical scheme \eqref{eq:gennew}, we obtain the following equation for the centered error:
\begin{equation}
    e^{n+1}_K-\bar{e}^{n+1}=e^n_K-\bar{e}^n+\Delta t\mathcal{L}_{b,h}e^{n+1}_K+\Delta tE^{n+1}_K.
\end{equation}
We test the error equation at the new time level with the error component $e^{n+1}-\bar e^{n+1}$. By the dissipation property discussed in Subsection \ref{subsec:detailed_balance}, $\Ew_{b,h}(q^n)\leq\Ew_{b,h}(q^0)$ for all $n\geq1$. Together with Theorem \ref{thm:pde} and Lemma \ref{lem:stationary}, we can have $\Ew_{b,h}(\hat{q}^n)<+\infty$ and $\Ew_{b,h}(e^n)<+\infty$ for all $n\geq1$. The discrete integration-by-parts formula then yields the following energy identity:
\begin{align*}
    &\sum_{K\in\mathcal{V}_{b,h}}{\hat{\pi}^b_K\left(e^{n+1}_K-\bar{e}^{n+1}\right)^2}\\
    &\qquad=\sum_{K\in\mathcal{V}_{b,h}}{\hat{\pi}^b_K\left(e^{n+1}_K-\bar{e}^{n+1}\right)\left(e^n_K-\bar{e}^n\right)}+\Delta t\sum_{K\in\mathcal{V}_{b,h}}{\hat{\pi}^b_K\left(e^{n+1}_K-\bar{e}^{n+1}\right)E^{n+1}_K}-\Delta t\Ew_{b,h}\cc{e^{n+1}}.
\end{align*}
By Young's inequality,
\begin{equation*}
    \norm{e^{n+1}-\bar{e}^{n+1}}^2_{0,b,h}\leq\norm{e^n-\bar{e}^n}^2_{0,b,h}+\Delta t\norm{E^{n+1}}^2_{-1,b,h}-\Delta t\Ew_{b,h}\cc{e^{n+1}}.
\end{equation*}
The resulting inequality reflects the balance between the dissipation generated by the discrete operator and the consistency residual. The discrete Dirichlet energy controls the zero-mean error through the uniform discrete Poincar\'e inequality, with a constant independent of the truncation size and mesh size. Consequently, we obtain the following recursive estimate:
\begin{equation}\label{eq:error_inequality}
    \left(1+C_P^{-1}\Delta t\right)\norm{e^{n+1}-\bar{e}^{n+1}}^2_{0,b,h}\leq\norm{e^n-\bar{e}^n}^2_{0,b,h}+\Delta t\left\|E^{n+1}\right\|^2_{-1,b,h},
\end{equation}
where $C_P$ is the discrete Poincar\'e constant. The contraction estimate can now be combined with the exponentially decaying consistency bound in Theorem~\ref{thm:consistency} to obtain the long-time decay,
\begin{equation}
    \norm{e^n-\bar{e}^n}^2_{0,b,h}\leq\cc{1+C^{-1}_P\Delta t}^{-n}\norm{e^0-\bar{e}^0}^2_{0,b,h}+\Delta t\sum^n_{k=1}{\cc{1+C^{-1}_P\Delta t}^{-(n-k+1)}\norm{E^k}^2_{-1,b,h}}.
\end{equation}
In particular, the contraction factor is independent of the truncation size and mesh size, owing to the uniformity of the discrete Poincar\'e constant. We can therefore combine this estimate with the exponentially decaying consistency bound in Theorem~\ref{thm:consistency} to obtain the long-time decay of the zero-mean error,
\begin{equation*}
    \norm{e^n-\bar{e}^n}_{0,b,h}\leq C(q_0,V,d,\alpha,\beta)e^{-\tilde{\eta}n\Delta t}\cc{\norm{e^0-\bar{e}^0}_{0,b,h}+h+\Delta t},
\end{equation*}
where the constants are independent of truncation size and mesh size.

It remains to estimate the discrete mean error $\bar e^n$. Recall $u(t,\vec{x})=q(t,\vec{x})-1$ and correspondingly, we can set $\hat{u}^n_K:=\hat{q}^n_K-1$. Since the exact solution preserves its continuous Gibbs mean, the discrete mean error can be interpreted as a quadrature error arising from the approximation of the continuous Gibbs measure by its discrete counterpart,
\begin{align*}
    \bar{e}^n
    &=\sum_{K\in\V_{b,h}}{\hat{\pi}^b_K\cc{\hat{q}^n_K-1}}-\int_{\Omega_{b,h}}{\pi^b(\vec{x})\cc{q(n\Delta t,\vec{x})-1}}d\vec{x}\\
    &=\sum_{K\in\mathcal{V}_{b,h}}{\hat{\pi}^b_K\hat{u}^n_K}-\int_{\Omega_{b,h}}{\pi^b(\vec{x})u\cc{n\Delta t,\vec{x}}}d\vec{x}\\
    &=\sum_{K\in\V_{b,h}}{\hat{\pi}^b_K\cc{\frac{1}{m_K}\int_K{\cc{u\cc{n\Delta t,\vec{x}_K}-\frac{Z_{b,h}\pi(\vec{x})}{Z_b\pi_K}u\cc{n\Delta t,\vec{x}}}}d\vec{x}}}.
\end{align*}
The above representation separates the contributions from the sampling of the exact solution and the approximation of the Gibbs weight. It allows us to estimate the mean error by the same weighted cellwise arguments used in the consistency analysis. Following the same argument as in Subsection~\ref{subsec:temporal-cellwise}, we obtain the following estimate,
\begin{equation}\label{eq:mean_error_estimate}
    \Norm{\bar{e}^n}\leq C(q_0,V)e^{-\eta n\Delta t} h.
\end{equation}

Combining the estimates for the zero-mean error component and the discrete mean error, we obtain the  uniform-in-truncation error estimate in Theorem \ref{thm:total_error_estimate}.

\end{proof}

\section{Numerical experiments}\label{sec:numerics}
In this section, we investigate the accuracy, discrete spectral gaps, and long-time error behavior of the finite volume schemes. All experiments are performed using the two-dimensional implicit scheme~\eqref{eq:gennew}, with $\mathcal B(s)=s/(e^s-1)$ for SG scheme and $\mathcal B(s)=e^{-s/2}$ for SQRA scheme. The discrete initial datum is obtained by sampling the continuous initial datum at the cell centers and normalizing it with respect to the discrete Gibbs measure:
\begin{equation*}
    q_K^0=\left(\sum_{L\in\V_{b,h}}\hat\pi_L^b q(0,\vec x_L)\right)^{-1}q(0,\vec x_K).
\end{equation*}
Throughout this section, we measure the error in the weighted norm $\|\hat q^n-q^n\|_{0,b,h}$.

\subsection{A radially symmetric potential}

We first consider the potential
\begin{equation*}
    V(x,y)=x^2+y^2+\cos\sqrt{1+x^2+y^2}.
\end{equation*}
On the truncated domain $B(\vec{0},\ell)$, we take the reference solution as
\begin{equation*}
    q(t,(x,y))
    =1+0.8e^{-\lambda t}
    \sum_{n=0}^\infty c_n(x^2+y^2)^n,
\end{equation*}
where the coefficients satisfy the recurrence relation
\begin{equation*}
    c_{n+1}=\frac{1}{(n+1)^2}\left(\sum_{j=0}^{n-1}a_j(n-j)c_{n-j}-\frac{\lambda}{4}c_n\right),\qquad n\geq0,
\end{equation*}
with the coefficients $a_j$ given by the Taylor expansion
\begin{equation*}
    1-\frac{\sin\sqrt{1+z}}{2\sqrt{1+z}}=\sum_{j=0}^{\infty}a_jz^j.
\end{equation*}
We choose the smallest positive radial eigenvalue $\lambda$ satisfying the Neumann condition $\sum_{n\geq1}nc_n\ell^{2n-2}=0$. The corresponding eigenfunction is normalized to have unit
$L^\infty$ norm, with $c_0>0$. Since the eigenfunction has zero Gibbs mean, the initial datum has unit Gibbs mean.

\begin{figure}[!htbp]
    \centering
    \includegraphics[height=.42\textwidth,keepaspectratio]
        {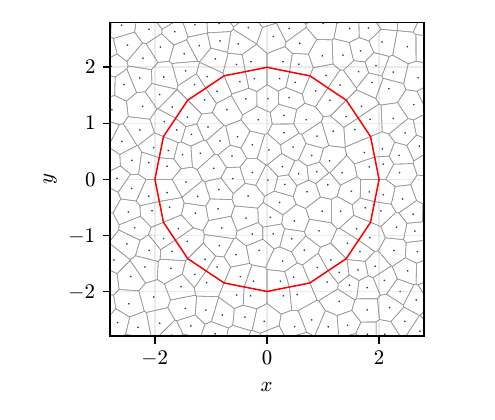}\hfill
    \includegraphics[height=.42\textwidth,keepaspectratio]
        {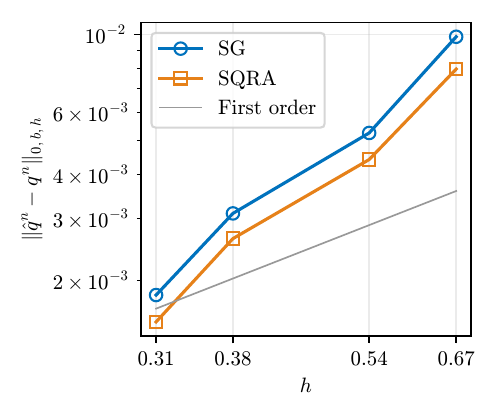}
    \caption{An extended nonuniform Voronoi mesh with the computational boundary marked in red (left), and errors at $t=0.25$ for the SG and SQRA schemes (right).}
    \label{fig:v3accuracy}
\end{figure}

We first examine the accuracy of the two schemes at $t=0.25$, with $\ell=2$ and $\Delta t=3.125\times10^{-5}$. As shown in Figure~\ref{fig:v3accuracy}, the two schemes exhibit similar convergence behavior, with slightly smaller errors for SQRA on all four meshes. Despite some variation between successive refinements, the observed convergence orders are consistently higher than one.

\begin{figure}[!htbp]
    \centering
    \includegraphics[width=\textwidth]{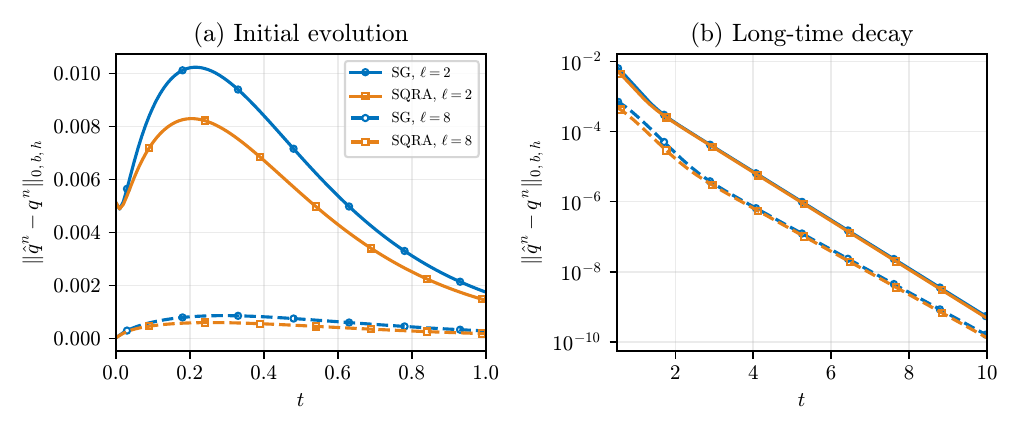}
    \caption{Initial evolution and long-time decay of the errors for the radial potential on polygonal approximations of $B(\vec{0},\ell)$ with radii $\ell=2,8$.}
    \label{fig:radiallong}
\end{figure}

For the same potential, we examine the long-time behavior of the error for $\ell=2,8$, with $\Delta t=2.5\times10^{-4}$. As shown in Figure~\ref{fig:radiallong}, the errors initially increase and then decay as the numerical and reference solutions approach equilibrium. After a short transient, the error curves become nearly linear on the semilogarithmic scale, indicating exponential decay. Although SQRA yields smaller errors at early times, the two schemes exhibit similar decay rates for each radius, and their errors become comparable at later times. Exponential decay is observed on both computational domains, despite the substantial difference in their sizes. Note that the reference initial datum and the boundary mesh vary with $\ell$, so the comparison also reflects their influence on the error.

We next examine the discrete spectral gaps on truncated domains with $\ell=2,4,6,8$. The computational domains are regular polygons with 16, 32, 48 and 64 sides inscribed in the corresponding disks, respectively. Each polygon is kept fixed during mesh refinement. We use three mesh scales, with comparable actual values of $h$ across the four domains at each level. By detailed balance (Subsection~\ref{subsec:detailed_balance}), we compute the smallest positive eigenvalue of the full two-dimensional negative spatial generator through its symmetric representation. As shown in Table~\ref{tab:v3spectral}, the spectral gaps of both schemes increase under mesh refinement, while the difference between SG and SQRA decreases. At each mesh scale, the gaps on the larger domains are close, although they do not vary monotonically with $\ell$. All computed values remain above $1.4247$. Thus, the spectral gaps remain separated from zero across the tested domains and mesh scales, consistently with the uniform discrete Poincar\'e inequality in our analysis.

\begin{table}[!htbp]
    \centering\small
    \setlength{\tabcolsep}{4pt}
    \begin{tabular}{clrrrr}
        \hline
        $h$ & Scheme
        & $\ell=2$ & $\ell=4$ & $\ell=6$ & $\ell=8$ \\
        \hline
        $0.621$ & SG
        & 1.607162 & 1.428317 & 1.424716 & 1.424716 \\
        & SQRA
        & 1.612756 & 1.434987 & 1.431994 & 1.431994 \\
        \hline
        $0.467$ & SG
        & 1.629212 & 1.444025 & 1.446456 & 1.444025 \\
        & SQRA
        & 1.632162 & 1.448242 & 1.450305 & 1.448243 \\
        \hline
        $0.330$ & SG
        & 1.640986 & 1.457902 & 1.456846 & 1.456846 \\
        & SQRA
        & 1.642640 & 1.459886 & 1.459030 & 1.459030 \\
        \hline
    \end{tabular}
    \caption{Discrete spectral gaps for SG and SQRA on four
    polygonal domains under mesh refinement. Each interval
    contains the actual values of $h$ for the four domains.}
    \label{tab:v3spectral}
\end{table}

\subsection{A nonconvex four-well potential}

Now, we consider the following potential
\begin{equation*}
    V(x,y)=(x^2-1)^2+(y^2-1)^2
\end{equation*}
on $\Omega_{b,h}=(-\ell,\ell)^2$, with $\ell=2,8$. 
Note that the four-well potential does not satisfy the far-field strong convexity condition in Assumption~\ref{ass:convexity}, which is used in Theorem~\ref{thm:pde} to establish uniform
regularity estimates for the exact solution.

By separation of variables, we obtain the reference solution
\begin{equation*}
    q(t,(x,y))=\left(1+0.8e^{-\lambda t}\sum_{n\geq0}c_nx^n\right)\left(1+0.8e^{-\lambda t}\sum_{n\geq0}c_ny^n\right).
\end{equation*}
Here $c_0=0$, and the coefficients satisfy the recurrence relation
\begin{equation*}
    c_{n+2}=\frac{4(n-2)c_{n-2}-(4n+\lambda)c_n}{(n+2)(n+1)},\qquad n\geq0,
\end{equation*}
with negative indices set to zero. We choose the smallest positive eigenvalue associated with an odd Neumann eigenfunction and normalize the coefficients by $\sum_{n\geq0}c_n\ell^n=1$, with $c_1>0$. The numerical solutions are computed on nonuniform Voronoi meshes with $\Delta t=3.125\times10^{-4}$.

\begin{figure}[!htbp]
    \centering
    \includegraphics[width=\textwidth]{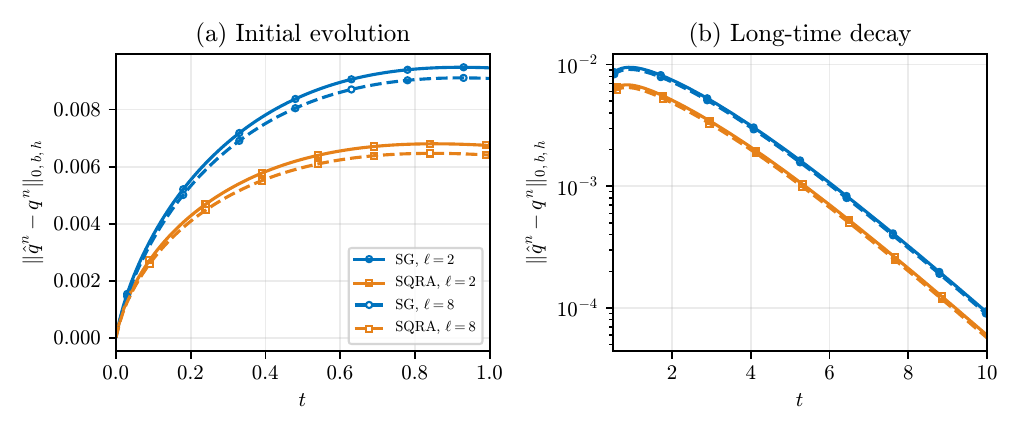}
    \caption{Initial evolution and long-time decay of the errors for the four-well potential on $(-\ell,\ell)^2$ with $\ell=2,8$.}
    \label{fig:v3long}
\end{figure}

As shown in Figure~\ref{fig:v3long}, the errors of both schemes decay exponentially after an initial transient, although at a considerably slower rate than in the uniformly convex example. The SQRA scheme yields smaller errors than SG, while the two schemes exhibit similar decay rates. For each scheme, the error curves for $\ell=2$ and $\ell=8$ are close at early times and nearly coincide at later times, indicating little sensitivity of either the error magnitude or the decay rate to the size of the computational domain in this experiment.
This suggests that the spectral gap could also be uniform with respect to the expanding domains and meshes. Though the far-field strong convexity condition in Assumption~\ref{ass:convexity} is not satisfied, the observed error behavior suggests that truncation-uniform exponential decay may also hold for more general confining potentials, provided that suitable weighted regularity and decay estimates are available for the exact solution.

\section*{Acknowledgment}
The work of L. Li was partially supported by NSFC 12371400.


\appendix

\section{Geometric and reconstruction estimates}\label{app:geometry}
Let $\mathcal{T}_h=(\V_h,\E_h,\mathcal{P}_h)$ be a Voronoi mesh, and let $\D_h$ be its dual Delaunay triangulation. As described in Subsection~\ref{sec:reconstruction}, a grid function $u$ defined on $\V_{b,h}$ is first extended to the enlarged vertex set $\V^+_{b,h}$ and then reconstructed as a continuous piecewise affine function on $\D_{b,h}$. The purpose of this section is to establish the geometric estimates and reconstruction norm equivalences stated in Theorem~\ref{thm:H1}. Recall that
\begin{equation*}
    \V_{b,h}\subset\V_h,\qquad\D_{b,h}\subset\D_h,\qquad\Omega_{b,h}=\operatorname{int}\left(\bigcup_{K\in\V_{b,h}}\overline K\right),\qquad\Omega^+_{b,h}=\operatorname{int}\left(\bigcup_{D\in\D_{b,h}}\overline D\right).
\end{equation*}
Notice that auxiliary reconstruction domain $\Omega^+_{b,h}$ does not necessarily contain $\Omega_{b,h}$.

For simplicity, we use the same notation $\I_{b,h}u$ for both the extended grid function and its piecewise affine interpolant. In particular, the extended nodal values are given by
\begin{equation*}
    \cc{\I_{b,h}u}_K=u_{P(K)},\qquad\text{for all }K\in\V^+_{b,h},
\end{equation*}
where $P(K)\in\V_{b,h}$ is chosen as in Subsection~\ref{sec:reconstruction}. By the construction of $\D_{b,h}$, each additional vertex shares a Delaunay simplex with at least one retained vertex. Consequently, each retained nodal value $u_K$ is copied to at most $d|\D_K|$ additional vertices. The uniform mesh regularity then provides a bound on the replication multiplicity that is independent of the truncation size and mesh size. Moreover, the extension introduces no additional degrees of freedom into the finite volume scheme and leaves the discrete homogeneous Neumann boundary condition unchanged.

\subsection{Interpolation and affine mappings}
We first derive the local \(L^2\) estimates for the piecewise affine reconstruction using affine mappings. For each $D\in\D_{b,h}$, let $\varphi^D_K$ be the linear basis function associated with the vertex $\vec{x}_K$, satisfying
\begin{equation}\label{eq:linear_basis}
    \varphi^D_K(\vec{x}_L)=\delta_{KL},\qquad\text{for all }K,L\in\V_D,
\end{equation}
where $\delta_{KL}$ is the Kronecker delta. The piecewise affine interpolation can then be expressed as
\begin{equation}\label{eq:interpolation_affine}
    \I_{b,h}u(\vec{x})=\sum_{D\in\D_{b,h}}\sum_{K\in\V_D}u_{P(K)}\varphi^D_K(\vec{x})\chi_D(\vec{x}).
\end{equation}
Let $\vec{e}_0=\vec{0}$ and let $\{\vec{e}_i\}_{i=1}^d$ be the standard basis of $\R^d$. Denote by $\hat{D}$ the reference simplex with vertices $\{\vec{e}_i\}_{i=0}^d$, and let $\{\phi_i\}_{i=0}^d$ be its linear basis functions, satisfying
\begin{equation*}
    \phi_i(\vec{e}_j)=\delta_{ij},\qquad i,j=0,1,\ldots,d.
\end{equation*}
For each $D\in\D_h$, we enumerate its vertices as $\{\vec{x}_{K_i}\}_{i=0}^d$. There exists an affine mapping $F_D:\R^d\to\R^d$ defined by
\begin{equation*}
    F_D(\vec{y}):=A_D\vec{y}+\vec{x}_{K_0},\qquad A_D:=\left(\vec{x}_{K_1}-\vec{x}_{K_0},\dots,\vec{x}_{K_d}-\vec{x}_{K_0}\right),
\end{equation*}
such that $F_D(\hat{D})=D$ and $F_D(\vec{e}_i)=\vec{x}_{K_i}$. The linear basis functions on $D$ are therefore given by
\begin{equation*}
    \varphi^D_{K_i}(\vec{x})=\phi_i\circ F_D^{-1}(\vec{x}),\qquad i=0,1,\ldots,d.
\end{equation*}

Since the standard simplex can be mapped to the equilateral simplex by an affine transformation, by symmetry we can claim that for $i,j=0,1,\dots,d$,
\begin{equation*}
    \int_{\hat{D}}{\phi_i(\vec{x})}d\vec{x}=\int_{\hat{D}}{\phi_j(\vec{x})}d\vec{x}.
\end{equation*}
It follows that
\begin{equation}
    \int_{\hat{D}}{\phi_i(\vec{x})}d\vec{x}=\frac{1}{d+1}\int_{\hat{D}}{\sum^d_{j=0}{\phi_j(\vec{x})}}d\vec{x}=\frac{|\hat{D}|}{d+1}=\frac{1}{(d+1)!}.
\end{equation}
Let $\phi'(\vec{x})$ be a linear basis function on the standard simplex $\hat{D}'\subset\mathbb{R}^{d+1}$. By calculus one can easily verify that for $i=1,\dots,d$,
\begin{equation}
    \int_{\hat{D}}{\phi_0(\vec{x})\phi_i(\vec{x})}d\vec{x}=\int_{\hat{D}'}{\phi'(\vec{x}')}d\vec{x}'=\frac{1}{(d+2)!},
\end{equation}
which by symmetry can be generalized to inner product of $\phi_i$ and $\phi_j$ on $\hat{D}$ for each $i,j=0,1,\dots,d$ and $i\neq j$. Consequently,
\begin{equation}
    \int_{\hat{D}}{\phi^2_i(\vec{x})}d\vec{x}=\int_{\hat{D}}{\phi_i(\vec{x})}d\vec{x}-\int_{\hat{D}}{\sum_{j\neq i}{\phi_i(\vec{x})\phi_j(\vec{x})}}d\vec{x}=\frac{2}{(d+2)!}.
\end{equation}

Since all basis functions are on an equal footing when analyzing the $L^2$ norm of the piecewise linear interpolation $\mathcal{I}_{b,h}u$, it suffices to consider the nodal values $u_K$ for $K\in\mathcal{V}_D$. The shapes of the Voronoi cells and Delaunay triangles do not enter the analysis, which simplifies the problem and makes the proof transparent. Applying the affine transformation $F_D$ and using $|\det(A_D)|=d!m_D$, we obtain
\begin{equation*}
    \int_D|\I_{b,h}u(\vec{x})|^2d\vec{x}=\frac{m_D}{(d+1)(d+2)}\cc{\sum_{K\in\V_D}{u^2_{P(K)}}+\cc{\sum_{K\in\V_D}{u_{P(K)}}}^2}.
\end{equation*}
As a result, the following inequalities hold for every $D\in\D_{b,h}$,
\begin{equation}\label{eq:local_l2_equiv}
    \frac{1}{(d+1)(d+2)}\sum_{K\in\V_D}u^2_{P(K)}\leq\frac{1}{m_D}\int_D|\I_{b,h}u(\vec{x})|^2d\vec{x}\leq\frac{1}{d+1}\sum_{K\in\V_D}u^2_{P(K)}.
\end{equation}
The estimate depends only on the dimension and the volume of the simplex. To obtain the global $L^2$ norm equivalence, it remains to compare the sums of nodal values over the Delaunay simplices with the cell volumes of the underlying Voronoi mesh.

By the construction of the extension, each additional vertex copies the value of a retained vertex belonging to a common Delaunay simplex. Consequently, for each $K\in\V_{b,h}$,
\begin{equation*}
    \Norm{P^{-1}(K)}=\Norm{\{L\in\mathcal{V}^+_{b,h}:P(L)=K\}}\leq d\Norm{\D_K}\leq d\alpha^{-d}.
\end{equation*}
In addition, notice that $D\subset B(\vec{x}_K,h)$ for all $D\in\mathcal{D}_{b,h}$ and $K\in\V_D$. Consequently, the ball $B(\vec{x}_K,h)$ contains the almost disjoint union $\bigcup_{D\in\mathcal{D}_K}{D}$. It follows by \eqref{eq:meshballs} that
\begin{equation}\label{eq:cover_D}
    \Norm{\D_K}\alpha^dh^d\omega_d\leq\sum_{D\in\mathcal{D}_K}{m_D}\leq h^d\omega_d.
\end{equation}
Here $\omega_d$ is the volume of unit ball in $\R^d$. Since
\begin{equation*}
    \sum_{D\in\D_{b,h}}{m_D\sum_{K\in\V_D}u^2_{P(K)}}=\sum_{K\in\V_{b,h}}{\sum_{L\in P^{-1}(K)}{\sum_{D\in\D_L\cap\D_{b,h}}{m_Du^2_K}}}
\end{equation*}
the following inequality holds by \eqref{eq:meshballs}, \eqref{eq:meshcount} and \eqref{eq:local_l2_equiv}. And we can obtain \eqref{eq:massboth},
\begin{equation}
    C(d,\alpha)^{-1}\sum_{K\in\mathcal V_{b,h}}m_Ku_K^2\le\int_{\Omega^+_{b,h}}|\mathcal I_{b,h}u|^2\,dx\le C(d,\alpha)\sum_{K\in\mathcal V_{b,h}}m_Ku_K^2,
\end{equation}

\subsection{Equivalence of the reconstructed and discrete gradient seminorms}
\label{appsubsec:paths-scaling}
We next establish the equivalence between the gradient seminorm of the piecewise affine reconstruction and the discrete seminorm associated with the interior Voronoi faces. Since $\mathcal{I}_{b,h}u(\vec{x})$ is affine on each simplex $D\in\D_{b,h}$, its gradient is given by
\begin{equation*}
    \nabla \mathcal{I}_{b,h}u(\vec{x})=\sum_{D\in\mathcal{D}}{\left(A^{-1}_D\right)^T\vec{w}_D\chi_D(\vec{x})},
\end{equation*}
where $\vec{w}_D\in \mathbb{R}^d$ has components $w_i=u_{P(K_i)}-u_{P(K_0)}$ for $i=1,\cdots,d$. Since by \eqref{eq:meshballs},
\begin{equation*}
    (d!)(\alpha h)^d\omega_d\leq\left|\text{det}(A_D)\right|=(d!)m_D\leq(d!)h^d\omega_d.
\end{equation*}
Notice that $2^{-1/2}\alpha h\leq\|A_D\|_2\leq d^{1/2}h$ and $\alpha h\leq h_{K|L}\leq h$ for all $D\in\mathcal{D}_{b,h}$ and $K,L\in\mathcal{V}_D$. Hence, there exists a constant $C(d,\alpha)$ such that
\begin{equation*}
    C(d,\alpha)^{-1}\sum^d_{i=1}{\Norm{\frac{u_{P(K_i)}-u_{P(K_0)}}{h_{K_i|K_0}}}^2}\leq\left|\left(A^{-1}_D\right)^T\vec{w}_D\right|^2_2\leq C(d,\alpha)\sum^d_{i=1}{\Norm{\frac{u_{P(K_i)}-u_{P(K_0)}}{h_{K_i|K_0}}}^2}.
\end{equation*}
Since the choice of the reference vertex $K_0$ is arbitrary, the above estimate holds with any vertex of $D$ as the reference vertex. By summing over all choices of the reference vertex and using the symmetry of the resulting sums, we obtain
\begin{equation}\label{eq:affine_gradient}
    \begin{aligned}
        C(d,\alpha)^{-1}\sum_{K,L\in\mathcal{V}_D}{\Norm{\frac{u_{P(L)}-u_{P(K)}}{h_{K|L}}}^2}
        &\leq\frac{1}{m_D}\int_D{\left|\nabla \mathcal{I}_{b,h}u(\vec{x})\right|^2_2}d\vec{x}\\
        &\leq C(d,\alpha)\sum_{K,L\in\mathcal{V}_D}{\Norm{\frac{u_{P(L)}-u_{P(K)}}{h_{K|L}}}^2},
    \end{aligned}
\end{equation}
where the constant $C(d,\alpha)$ depends only on $d$ and $\alpha$. Since two vertices of a Delaunay simplex need not be Voronoi neighbors, \eqref{eq:affine_gradient} is not sufficient to obtain \eqref{eq:gradboth}. Here we extend the notation $h_{K|L}:=|\vec{x}_L-\vec{x}_K|$ to all distinct $K,L\in\V^+_{b,h}$, even when the corresponding Voronoi cells do not share a face.

The first inequality in \eqref{eq:affine_gradient} follows from the local estimate and the Voronoi–Delaunay duality. Since $K|L\in\E_{K|L}$ implies that $K,L\in\V_D$ for some $D\in\D_h$, that is
\begin{align*}
    \sum_{D\in\D_{b,h}}{m_D\sum_{K,L\in\mathcal{V}_D}{\Norm{\frac{u_{P(L)}-u_{P(K)}}{h_{K|L}}}^2}}
    &\geq\sum_{D\in\D_{b,h}}{\sum_{K\in\mathcal{V}_D}{\sum_{L\in\V_K\cap\V_D}m_D\Norm{\frac{u_{P(L)}-u_{P(K)}}{h_{K|L}}}^2}}\\
    &\geq\sum_{K|L\in\E_{b,h}}{\Norm{\frac{u_{P(L)}-u_{P(K)}}{h_{K|L}}}^2\sum_{D\in\D_K\cap\D_L}{m_D}}.
\end{align*}
Recall \eqref{eq:meshballs} and $2d\beta m_K\leq m_{K|L}h_{K|L}\leq2d m_K$ for all $K|L\in\E_{b,h}$. It follows that
\begin{equation}
    \sum_{K|L\in\E_{b,h}}\frac{m_{K|L}}{h_{K|L}}|u_L-u_K|^2\leq C(d,\alpha)\int_{\Omega^+_{b,h}}|\nabla \mathcal I_{b,h}u|^2dx.
\end{equation}

The reverse inequality is more involved. The summation in \eqref{eq:affine_gradient} is over the Delaunay edges, which is a larger set containing the Voronoi faces. For each $D\in\D_{b,h}$ and $K,L\in\V_D$, we hope to find a path $\Gamma_{K|L}:\mathbb{N}\to\V_{b,h}$ from $P(K)$ to $P(L)$ on Voronoi graph $(\V_{b,h},\E_{b,h})$ with $\Gamma_{K|L}(0)=K$ and $\Gamma_{K|L}(N_{K|L})=L$. Then
\begin{equation}\label{eq:path}
    \Norm{\frac{u_{P(L)}-u_{P(K)}}{h_{K|L}}}^2\leq\frac{N_{K|L}}{\alpha^2}\sum^{N_{K|L}}_{i=1}{\Norm{\frac{u_{\Gamma_{K|L}(i)}-u_{\Gamma_{K|L}(i-1)}}{h_{\Gamma_{K|L}(i-1)|\Gamma_{K|L}(i)}}}^2}.
\end{equation}
Recall the definition of assignment mapping $P:\V^+_{b,h}\to\V_{b,h}$, and the following inequality holds for all $D\in\D_{b,h}$ with $K,L\in\V_D$,
\begin{equation*}
    \Norm{\vec{x}_{P(L)}-\vec{x}_{P(K)}}\leq\Norm{\vec{x}_{P(L)}-\vec{x}_L}+\Norm{\vec{x}_L-\vec{x}_K}+\Norm{\vec{x}_K-\vec{x}_{P(K)}}\leq3h.
\end{equation*}
Therefore, it suffices to construct a path for every pair of cells $K,L\in\V_{h,b}$ whose cell centers satisfy $|\vec{x}_L-\vec{x}_K|\leq3h$. Consider the following convex set
\begin{equation*}
    \CC{\vec{x}\in\R^d:\text{dis}\cc{\vec{x},\lambda\vec{x}_K+(1-\lambda)\vec{x}_L}<\alpha h/2\text{ for some }0\leq\lambda\leq1}.
\end{equation*}
By \eqref{eq:meshballs} and convexity of $\Omega_{b,h}$, this set is still contained in $\Omega_{b,h}$. Hence, there exists a continuous path $\gamma:[0,1]\to\R^d$ connecting $\vec{x}_{P(K)}$ and $\vec{x}_{P(L)}$, and $\gamma([0,1])\subset\Omega_{b,h}$. By a sufficiently small perturbation, we may further assume that $\gamma$ does not lie along any face of the Voronoi tessellation, and the continuous path enter each cell at most once. Consequently, the path induces a sequence of Voronoi cells traversed by $\gamma$, which we denote by $\Gamma_{K|L}$, with $\Gamma_{K|L}(k)$ representing the $k$-th cell visited by the path. Note that each Voronoi cell visited by $\Gamma_{K|L}(k)$ is contained in the ball $B(\vec{x}_{K|L},3h)$. Then \eqref{eq:meshballs} implies that the number of cells visited by $\gamma$ is at most $(3\alpha^{-1})^d$, that is,
\begin{equation*}
    N_{K|L}\leq \cc{3\alpha^{-1}}^d,\qquad\text{for all }K,L\in\V_{b,h}\text{ with }\Norm{\vec{x}_L-\vec{x}_K}\leq3h.
\end{equation*}
We next establish a uniform bound on the multiplicity with which a given Voronoi face can be used by these paths. For arbitrary Voronoi face $K'|L'\in\E_{b,h}$, if a path $\Gamma_{K|L}$ contains $K'$ and $L'$. Then both the cell $K,L$ are contained in the ball $B(\vec{x}_{K'|L'},4h)$. Consequently, the number of possible pairs $K',L'$ is uniformly bounded, independently of the truncation size and mesh size. For simplicity we denote this number by $M_{K'|L'}$,
\begin{equation*}
    M_{K'|L'}\leq d\alpha^{-d} \cc{4\alpha^{-1}}^d,\qquad\text{for all }K'|L'\in\E_{b,h},
\end{equation*}
where the factor $d\alpha^{-d}$ is due to $|\D_K\cap\D_L|\leq d\alpha^{-d}$ for all $K,L\in\D_{b,h}$. Combining the uniform path length bound with the uniform multiplicity bound, and summing over all Delaunay edges, we obtain the desired reverse inequality,
\begin{align*}
    &\sum_{D\in\D_{b,h}}{m_D\sum_{K,L\in\V_D}{\Norm{\frac{u_{P(L)}-u_{P(K)}}{h_{K|L}}}^2}}
    \leq\sum_{D\in\D_{b,h}}{m_D\sum_{K,L\in\V_D}{\frac{N_{K|L}}{\alpha^2}\sum^{N_{K|L}}_{i=1}{\Norm{\frac{u_{\Gamma_{K|L}(i)}-u_{\Gamma_{K|L}(i-1)}}{h_{\Gamma_{K|L}(i-1)|\Gamma_{K|L}(i)}}}^2}}}\\
    &\qquad\leq\frac{h^d\omega_d}{(\alpha h)^d\omega_d}(2d\beta)^{-1}\frac{(3\alpha^{-1})^d}{\alpha^2}\cc{4\alpha^{-1}}^d\sum_{K|L\in\E_{b,h}}{\frac{m_{K|L}}{h_{K|L}}\Norm{u_L-u_K}^2},
\end{align*}
where we make use of \eqref{eq:meshballs} and $2d\beta m_K\leq m_{K|L}h_{K|L}\leq2d m_K$. Consequently, we can obtain
\begin{equation*}
    \int_{\Omega^+_{b,h}}|\nabla \mathcal I_{b,h}u|^2dx\leq C(d,\alpha,\beta)\sum_{K|L\in\E_{b,h}}\frac{m_{K|L}}{h_{K|L}}|u_L-u_K|^2.
\end{equation*}

\section{Uniform John property}\label{app:John}
In this section, we derive the uniform John property for the auxiliary $\Omega^+_{0,h}$. Recall there exist positive constants $R_1$, $R_2$ independent of mesh size such that
\begin{equation*}
    B(\vec{0},R_1)\subset\Omega_{0,h}\subset B(\vec{0},R_2)
\end{equation*}
A bounded domain $\Omega^+_{0,h}$ is a John domain with center $\vec{0}$ if there exists $c_{0,h}>0$ such that, for every $\vec{x}\in\Omega^+_{0,h}$, there is an arclength-parametrized curve $\gamma:[0,\ell]\to\Omega^+_{0,h}$ satisfying
\begin{equation}\label{eq:John-definition}
    \dist\cc{\gamma(s),\partial\Omega^+_{0,h}}\geq c_{0,h}s,\qquad\text{for all }0\leq s\leq\ell.
\end{equation}
and $\gamma(0)=\vec{x}$,$\gamma(\ell)=\vec{0}$. We then show that the constant $c_{0,h}$ can be chosen independently of the mesh size. For arbitrary $\vec{x}\in\Omega^+_{0,h}$, we construct a path in two stages. In the first stage, we connect $\vec{x}$ to a retained generating point lying at distance greater than $2h$ from $\partial\Omega_{0,h}$, using a path of length bounded by a fixed multiple of $h$. In the second stage, we follow the radial segment from this point to $\vec{0}$. The first stage uses the complete Delaunay stars of retained generators, whereas the second stage follows from the convexity of $\Omega_{0,h}$ and the fixed interior ball $B(\vec{0},R_1)$.

We first consider a retained generating point $\vec{x}_K\in\mathcal{P}_{0,h}$ with $\dist(\vec{x}_K,\partial\Omega_{0,h})>2h$. Let $0<h<R_1/8$ and $\vec{x}\neq\vec{0}$. For this case we set
\begin{equation*}
    \gamma^1_K(s)=\cc{1-\Norm{\vec{x}_K}^{-1}s}\vec{x}_K,\qquad 0\leq s\leq|\vec{x}_K|,
\end{equation*}
which is the radial segment from $\vec{x}_K$ to $\vec{0}$, parametrized by arclength. By convexity of $\Omega_{0,h}$, the inclusions $B(\vec{x}_K,2h)\subset\Omega_{0,h}$ and $B(\vec{0},R_1)\subset\Omega_{0,h}$ imply that
\begin{equation*}
    \cc{1-\Norm{\vec{x}_K}^{-1}s}B\cc{\vec{x}_K,2h}+\Norm{\vec{x}_K}^{-1}sB\cc{\vec{0},R_1}\subset\Omega_{0,h}.
\end{equation*}
Hence, the radial segment lies in $\Omega^+_{0,h}$, and
\begin{equation}\label{eq:John-radial}
    \dist\cc{\gamma^1_K(s),\partial\Omega^+_{0,h}}\geq\dist\cc{\gamma^1_K(s),\partial\Omega_{0,h}}-h\geq h+(R_1-2h)\frac{s}{|\vec{x}_K|}\geq h+\frac{R_1}{2R_2}s.
\end{equation}
Thus the radial segment satisfies the John condition with a constant independent of $h$. The additional term $h$ in \eqref{eq:John-radial} will allow us to append an initial path of length $\mathcal{O}(h)$ while retaining a uniform John constant.

We next consider a retained generating point $\vec{x}_K\in\mathcal{P}_{0,h}$ with $\dist(\vec{x}_K,\partial\Omega_{0,h})\leq2h$. Set $\vec{y}=(1-4R^{-1}_1h)\vec{x}_K$. Then by convexity and the interior ball condition,
\begin{equation*}
    (1-4R^{-1}_1h)B\cc{\vec{x}_K,\alpha h}+4R^{-1}_1hB\cc{\vec{0},R_1}\subset\Omega_{0,h},\qquad\Norm{\vec{y}-\vec{x}_K}\leq 4R^{-1}_1R_2h.
\end{equation*}
By a small perturbation, we can choose $\vec{y}'\in B(\vec{y},h/4)$ such that the segment $[\vec{x}_K,\vec{y}']$ crosses Voronoi cell boundaries only through the relative interiors of faces. Since this segment lies in $\Omega_{0,h}$, all cells traversed by it are retained, and we denote these cells by $\{K_i\}^N_{i=1}$ with $K_1=K$. Any two consecutive cells share a face of positive $(d-1)$-dimensional measure, so their generating points are connected by a Delaunay edge. Joining the generating points of consecutive cells thus yields a polygonal path from $\vec{x}_K$ to $\vec{x}_{K_N}$ along Delaunay edges. Denote $\gamma^2_K(s)$ as this path with arclength parametrization $s$. Recall the linear basis function $\varphi^D_K(\vec{x})$ defined in \eqref{eq:linear_basis}, and we set the piecewise linear function $\varphi_{0,h}$ satisfying
\begin{equation*}
    \varphi_{0,h}(\vec{x})=
    \left\{\begin{aligned}
        &\sum_{K\in\V_{b,h}\cap\V_D}{\varphi^D_K(\vec{x})},&\vec{x}\in D,\text{ with }D\in\D_{b,h},\\
        &0,&\vec{x}\notin\Omega^+_{bh}.
    \end{aligned}\right.
\end{equation*}
Then $\varphi_{0,h}(\vec{x})\in[0,1]$, and we have
\begin{equation}
    \dist(\vec{x},\partial\Omega^+_{0,h})\geq\cc{\Lips_{\overline{\Omega^+_{0,h}}}\cc{\varphi_{0,h}}}^{-1}\varphi_{0,h}(\vec{x})\geq\frac{2\alpha h}{d+1}\varphi_{0,h}(\vec{x}),\qquad\text{for all }\vec{x}\in\Omega^+_{0,h},
\end{equation}
where the second inequality follows from the fact that the altitude of $D\in\D_h$ is at least $2\alpha h$. Since on each edge of the polygonal path, both endpoints are retained, and therefore $\varphi_{0,h}(\gamma^2_K(s))=1$. We then obtain
\begin{equation}
    \dist\cc{\gamma^2_K(s),\partial\Omega^+_{0,h}}\geq\frac{2\alpha h}{d+1}\geq\frac{2\alpha}{d+1}\frac{s}{N}\geq\frac{2\alpha^{d+1}}{d+1}\cc{4\frac{R_2}{R_1}+3}^{-d}s,
\end{equation}
where the second inequality is due to that all traversed cells are contained in the ball $B(\vec{x}_K,(4R^{-1}_1R_2+3)h)$ and $N\leq\cc{\alpha^{-1}\cc{4R^{-1}_1R_2+3}}^d$. Since the endpoint $\vec{x}_{K_N}$ satisfies
\begin{equation*}
    \dist\cc{\vec{x}_{K_N},\partial\Omega_{0,h}}\geq4h-|\vec{y}'-\vec{y}|-|\vec{x}_{K_N}-\vec{y}'|>2h,
\end{equation*}
then we can obtain the desired path by concatenating $\gamma^2_K$ and $\gamma^1_{K_N}$.

Finally, we consider the arbitrary $\vec{x}\in\Omega^+_{0,h}$. Choose $D\in\D_{0,h}$ with $\vec{x}\in\overline D$, let $\vec{x}_D$ be its barycenter, and choose a retained generating point $\vec{x}_K$ with $K\in\V_{0,h}\bigcap\V_D$. We then follow the segments $[\vec{x},\vec{x}_D]$ and $[\vec{x}_D,\vec{x}_K]$. Denote $\gamma^3_K(s)$ as this path with arclength parametrization $s$. Since every altitude of $D$ is at least $2\alpha h$, so the distance from $\vec{x}_D$ to each face is at least $2(d+1)^{-1}\alpha h$. Since the signed distance to a face is affine, the following inequality holds for all $t\in[0,1]$,
\begin{equation*}
    \dist\cc{(1-\lambda)\vec{x}+\lambda\vec{x}_D,\partial D}\geq\frac{2\alpha h}{d+1}\lambda.
\end{equation*}
Then using $\operatorname{int}(D)\subset\Omega^+_{0,h}$ and $|\vec{x}_D-\vec{x}|\leq h$, the first segment satisfies
\begin{equation}
    \dist\cc{\gamma^3_K(s),\partial\Omega^+_{0,h}}\geq\frac{2\alpha}{d+1}s,\qquad\gamma^3_K(s)\in[\vec{x},\vec{x}_D].
\end{equation}
Notice that the barycentric coordinate associated with $\vec{x}_K$ is at least $1/(d+1)$ along $[\vec{x}_D,\vec{x}_K]$, and $\varphi_{0,h}(\vec{x}_D)\geq(1+d)^{-1}$. Hence, the second segment satisfies
\begin{equation}
    \dist\cc{\gamma^3_K(s),\partial\Omega^+_{0,h}}\geq\frac{2\alpha h}{(d+1)^2}\geq\frac{\alpha}{(d+1)^2}s,\qquad\gamma^3_K(s)\in[\vec{x}_D,\vec{x}_K].
\end{equation}
Since the endpoint $\vec{x}_K\in\mathcal{P}_{0,h}$, we can combine $\gamma^2_K$ and $\gamma^1_{K_N}$ to obtain a path from $\vec{x}$ to $\vec{0}$.

Here the lengths of the paths $\gamma^3_K$ and $\gamma^2_K$ are bounded above by $2h$ and $(\alpha^{-1}(4R_1^{-1}R_2+3))^d h$, respectively. It then follows from \eqref{eq:John-radial} that the John constants $c_{0,h}$ of $\Omega^+_{0,h}$ admit a uniform positive lower bound independent of $h$.

\section{Local normal gradient consistency estimates}
\label{app:weighted}
In this section, we establish the weighted consistency estimate for the normal gradient defect $J_2^{n+1}$. We use the interior face argument underlying \cite[Theorem 2.5]{heida2022consistency}, which uses ball averages for samples of exact solutions. Hence, we need to additionally estimate the difference between the ball average and the point value at each mesh site for exact solutions. Recall $\hat{q}^n_K:=q(n\Delta t,\vec{x}_K)$, and define
\begin{equation}
    \bar{q}^n_K:=\frac{1}{\Norm{B_K}}\int_{B_K}{q\cc{n\Delta t,\vec{x}}}d\vec{x},\qquad B_K:=B\cc{\vec{x}_K,2^{-1}\alpha h}.
\end{equation}
The factor $2^{-1}$ ensures that the distance from $\vec{x}_K$ to every face hyperplane is at least twice the radius of $B_K$, which is required by the interior face argument in \cite[Section~3]{heida2022consistency}. For each $K|L\in\E_{b,h}$, we write
\begin{align*}
    &\cc{I^{n+1}_1}_{K|L}:=\frac{1}{m_{K|L}}\int_{K|L}\vec n_{K|L}\cdot\nabla q\cc{(n+1)\Delta t,\vec{x}}\,d\sigma-\frac{\bar q_L^{n+1}-\bar q_K^{n+1}}{h_{K|L}},\\
    &\cc{I^{n+1}_2}_{K|L}:=\frac{\bar q_L^{n+1}-\bar q_K^{n+1}}{h_{K|L}}-\frac{\hat{q}^{n+1}_L-\hat{q}^{n+1}_K}{h_{K|L}},
\end{align*}
then $J^{n+1}_2=I^{n+1}_1+I^{n+1}_2$ pointwise. Recall \eqref{eq:meshballs} and $\bigcup_{L\in\V_K}{L}\subset B(\vec{x}_K,2h)$, it holds that
\begin{equation*}
    \sum_{L\in\V_K}{1}=\Norm{\V_K}\leq\cc{2\alpha^{-1}}^d,\qquad\text{for all }K\in\V_{b,h}.
\end{equation*}
Then the unweighted interior face estimate in the proof of\cite[Theorem~2.5]{heida2022consistency} (with $\kappa\equiv1$) gives
\begin{equation}
    m_{K|L}h_{K|L}\Norm{(I_1^{n+1})_{K|L}}^2\leq C(d,\alpha)h^2\cc{\norm{\nabla^2q\cc{(n+1)\Delta t,\vec{x}}}_{L^2(K)}^2+\norm{\nabla^2q\cc{(n+1)\Delta t,\vec{x}}}_{L^2(L)}^2}.
\end{equation}
Since the estimate is local to interior faces, it remains valid under the homogeneous Neumann boundary condition considered here. To estimate $I_2^{n+1}$, we make use of the mean value inequalities \cite[Theorem~2.1]{gilbargtrudinger2001},
\begin{equation*}
    \Norm{\hat{q}^{n+1}_K-\bar{q}^{n+1}_{K}}\leq2^{-3}(d+2)^{-1}(\alpha h)^2\norm{\Delta q\cc{(n+1)\Delta t,\vec{x}}}_{L^\infty\cc{B_K}},
\end{equation*}
which implies that
\begin{equation}
    \Norm{(I_2^{n+1})_{K|L}}^2\leq C(d,\alpha)h^2\cc{\norm{\Delta q\cc{(n+1)\Delta t,\vec{x}}}^2_{L^\infty\cc{B_K}}+\norm{\Delta q\cc{(n+1)\Delta t,\vec{x}}}^2_{L^\infty\cc{B_L}}}.
\end{equation}
As a result,
\begin{align*}
    &\sum_{K|L\in\E_{b,h}}{\hat{\pi}^b_{K|L}\Norm{J^{n+1}_2}^2_{K|L}}\\
    &\quad\leq C(d,\alpha)h^2Z^{-1}_{b,h}\sum_{K|L\in\E_{b,h}}{\pi_{K|L}\cc{\norm{\nabla^2q\cc{(n+1)\Delta t,\vec{x}}}_{L^2(K)}^2+\norm{\nabla^2q\cc{(n+1)\Delta t,\vec{x}}}_{L^2(L)}^2}}\\
    &\qquad+C(d,\alpha)h^2\sum_{K|L\in\E_{b,h}}{\hat{\pi}^b_{K|L}\cc{\norm{\Delta q\cc{(n+1)\Delta t,\vec{x}}}^2_{L^\infty\cc{B_K}}+\norm{\Delta q\cc{(n+1)\Delta t,\vec{x}}}^2_{L^\infty\cc{B_L}}}}.
\end{align*}

Recall $\Delta q=\partial_tq+\nabla V\cdot\nabla q$ and we have
\begin{equation*}
    \Norm{\Delta q\cc{(n+1)\Delta t,\vec{x}}}^2\leq2\Norm{\partial_tq\cc{(n+1)\Delta t,\vec{x}}}^2+2\Norm{\nabla q\cc{(n+1)\Delta t,\vec{x}}}^2\Norm{\nabla V(\vec{x})}^2.
\end{equation*}
Together with \eqref{eq:pde_lip} and \eqref{eq:nabla_VK}, we can obtain
\begin{equation*}
    \Norm{\Delta q\cc{(n+1)\Delta t,\vec{x}}}^2\leq C(q_0,V)e^{-2\eta n\Delta t}\Norm{V(\vec{x})}^2.
\end{equation*}
Applying Gr\"onwall's inequality to \eqref{eq:nabla_VK}, for each unit vector $\vec{v}$ and $0<h<h_0$ we have
\begin{equation}\label{eq:v_growth}
    e^{-M'_0h}V(\vec{x})\leq V(\vec{x}+h\vec{v})\leq e^{M'_0h}V(\vec{x}).
\end{equation}
Hence, 
\begin{equation}\label{eq:V_infty}
    \sum_{K|L\in\E_{b,h}}{\hat{\pi}^b_{K|L}\norm{V(\vec{x})}^2_{L^\infty\cc{K\cup L}}}\leq\sum_{K|L\in\E_{b,h}}{\cc{\pi^b_K+\pi^b_L}\norm{V(\vec{x})}^2_{L^\infty\cc{K\cup L}}}\leq 2de^{2M'_0h_0}\sum_{K\in\V_{b,h}}{\hat{\pi}^b_KV^2_K}.
\end{equation}
It follows by the confinement condition in Assumption \ref{ass:far-field-potential} that
\begin{equation}
    \sum_{K|L\in\E_{b,h}}{\hat{\pi}^b_{K|L}\cc{\norm{\Delta q\cc{(n+1)\Delta t,\vec{x}}}^2_{L^\infty\cc{B_K}}+\norm{\Delta q\cc{(n+1)\Delta t,\vec{x}}}^2_{L^\infty\cc{B_L}}}}\leq C(q_0,V,d)e^{-2\eta n\Delta t},
\end{equation}
where the constants are independent of truncation size and mesh size. We then obtain
\begin{align*}
    &\sum_{K|L\in\E_{b,h}}{\hat{\pi}^b_{K|L}\Norm{J^{n+1}_2}^2_{K|L}}\\
    &\quad\leq C(d,\alpha)h^2Z^{-1}_{b,h}\sum_{K|L\in\E_{b,h}}{\pi_{K|L}\norm{\nabla^2q\cc{(n+1)\Delta t,\vec{x}}}_{L^2\cc{K\cup L}}^2}+C(q_0,V,d)h^2e^{-2\eta n\Delta t}.
\end{align*}

It remains to sum the local $H^2$ terms with respect to the discrete Gibbs weights. However, the weighted $H^2$ estimate in Theorem \ref{thm:pde} does not directly control the unweighted Hessian contributions multiplied by $\pi_{K|L}$, since the ratio $\pi_{K|L}/\pi(\vec{x})$ need not be uniformly bounded in the far field. We therefore distinguish faces on which the potential varies moderately from the remaining faces. On the former, we use the local estimate together with the weighted $H^2$ bound. On the latter, we estimate the defect directly by the Lipschitz bound. We now divide the interior faces into
\begin{equation}
    \E^1_{b,h}:=\CC{K|L\in\E_{b,h}:|\nabla V(\vec{x})|\leq h^{-1}\text{ for all }\vec{x}\in K\bigcup L},\qquad\E^2_{b,h}:=\E_{b,h}\setminus\E^1_{b,h}
\end{equation}
Then $\Norm{V(\vec{x})-V(\vec{y})}\leq2$ for all $K|L\in\E^1_{b,h}$ with $\vec{x},\vec{y}\in K\bigcup L$. It follows that
\begin{equation}
    \begin{aligned}
        &\sum_{K|L\in\E^1_{b,h}}{\pi_{K|L}\norm{\nabla^2q((n+1)\Delta t,\vec{x})}^2_{L^2\cc{K\cup L}}}\\
        &\quad\leq e^2\sum_{K|L\in\E^1_{b,h}}{\int_{K\cup L}{\Norm{\nabla^2q((n+1)\Delta t,\vec{x})}^2\pi(\vec{x})}d\vec{x}}\leq C(q_0,V)e^{-2\eta n\Delta t},
    \end{aligned}
\end{equation}
We then consider the faces in $\E^2_{b,h}$. For each face $K|L\in\E^2_{b,h}$, there exists $\vec{x}\in K\bigcup L$ such that $|\nabla V(\vec{x})|>h^{-1}$. Combining \eqref{eq:V_K} and  \eqref{eq:v_growth}, we obtain
\begin{equation*}
    V_K\geq e^{-M'_0h_0}M'_0h^{-1},\qquad V_L\geq e^{-M'_0h_0}\cc{M'_0}^{-1}h^{-1},\qquad\text{for all }K|L\in\E^2_{b,h},
\end{equation*}
Hence, by \eqref{eq:V_infty}, the total discrete weight of the remaining faces satisfy
\begin{equation*}
    \sum_{K|L\in\E^2_{b,h}}{\hat{\pi}^b_{K|L}}\leq e^{2M'_0h_0}\cc{M'_0}^2h^2\sum_{K|L\in\E^2_{b,h}}{\hat{\pi}^b_{K|L}\cc{V^2_K+V^2_L}}\leq C(V,d)h^2\sum_{K\in\V_{b,h}}{\hat{\pi}^b_KV^2_K}
\end{equation*}
On the other hand, the Lipschitz estimate in \eqref{eq:pde_lip} gives
\begin{equation*}
    \left|\frac{q((n+1)\Delta t,\vec{x}_L)-q((n+1)\Delta t,\vec{x}_K)}{h_{K|L}}\right|\leq C(q_0,V)e^{-\eta n\Delta t},
\end{equation*}
and
\begin{equation*}
    \left|\frac{1}{m_{K|L}}\int_{K|L}\vec{n}_{K|L}\cdot\nabla q((n+1)\Delta t,\vec{x})\,d\sigma\right|\leq C(q_0,V)e^{-\eta n\Delta t}.
\end{equation*}
Here the second estimate is understood in the trace sense, which is ensured by the $H^2$ regularity. Therefore,
\begin{equation}
    \sum_{K|L\in\E^2_{b,h}}{\hat{\pi}^b_{K|L}\Norm{J^{n+1}_2}^2_{K|L}}\leq C(q_0,V)e^{-2\eta n\Delta t}\sum_{K|L\in\E^2_{b,h}}{\hat{\pi}^b_{K|L}}\leq C(q_0,V,d)h^2e^{-2\eta n\Delta t}
\end{equation}
Consequently,
\begin{equation}
    \sum_{K|L\in\E_{b,h}}{\hat{\pi}^b_{K|L}\Norm{J^{n+1}_2}^2_{K|L}}\leq C(q_0,V,d)h^2e^{-2\eta n\Delta t},
\end{equation}
and we obtain the required flux consistency estimate, with constants independent of the truncation size and mesh size.

\bibliographystyle{plain}
\bibliography{references}

\end{document}